\documentclass[a4paper,12pt]{amsart}
\usepackage{amsmath,amssymb,amsthm}
\usepackage[T1]{fontenc}
\usepackage{lmodern}
\usepackage[expansion=false]{microtype}
\usepackage{indentfirst}
\usepackage{iftex}
\ifPDFTeX
\input{glyphtounicode}
\fi
\newcommand{\NC}{N_c}
\newcommand{\NA}{N_{\mathrm{cat}}}
\newcommand{\NB}{N_{\mathrm{ball}}}
\newcommand{\NT}{N_{\mathrm{ctr}}}
\newcommand{\T}{\mathbb{T}}
\newcommand{\Q}{\mathbb{Q}}
\newcommand{\bd}{\bar\partial}
\newcommand{\inter}{\operatorname{int}}
\newcommand{\rank}{\operatorname{rank}}
\newcommand{\diam}{\operatorname{diam}}
\newcommand{\GL}{\mathrm{GL}}
\newcommand{\SU}{\mathrm{SU}}
\newcommand{\step}[1]{\par\smallskip\noindent\emph{#1.}\enspace\ignorespaces}
\usepackage[hidelinks]{hyperref}
\hypersetup{pdftitle={The number of holomorphic charts on S6},
 pdfauthor={Jianquan Ge, Kefeng Liu, Chao Qian, Zizhou Tang}}
\makeatletter
\@namedef{subjclassname@2020}{{\rm 2020} Mathematics Subject Classification}
\makeatother

\DeclareMathOperator{\RE}{Re}
\DeclareMathOperator{\IM}{Im}
\DeclareMathOperator{\dist}{dist}
\DeclareMathOperator{\Op}{Op}
\DeclareMathOperator{\supp}{supp}
\DeclareMathOperator{\cat}{cat}
\DeclareMathOperator{\Bl}{Bl}
\DeclareMathOperator{\Aut}{Aut}

\newcommand{\R}{\mathbb{R}}
\newcommand{\C}{\mathbb{C}}
\newcommand{\Z}{\mathbb{Z}}
\newcommand{\CP}{\mathbb{CP}}
\newcommand{\PP}{\mathbb{P}}

\theoremstyle{plain}
\newtheorem{thm}{Theorem}[section]
\newtheorem{lem}[thm]{Lemma}
\newtheorem{cor}[thm]{Corollary}
\newtheorem{prop}[thm]{Proposition}
\newtheorem*{shortprop}{Proposition}

\theoremstyle{definition}
\newtheorem{defn}[thm]{Definition}

\theoremstyle{remark}
\newtheorem{rem}[thm]{Remark}
\newtheorem*{shortrem}{Remark}

\numberwithin{equation}{section}
\allowdisplaybreaks[2]
\title[Holomorphic Charts on $S^6$]{The number of holomorphic charts on $S^6$}
\author[J.~Q.~Ge]{Jianquan Ge}
\address[J.~Q.~Ge]{School of Mathematical Sciences, Laboratory of Mathematics and Complex Systems, Beijing Normal University, Beijing 100875, P. R. China}
\email{jqge@bnu.edu.cn}

\author[K.~F.~Liu]{Kefeng Liu}
\address[K.~F.~Liu]{Mathematical Sciences Research Center, Chongqing University of Technology, Chongqing 400054, P. R. China}
\email{kefengliu@cqut.edu.cn}

\author[C.~Qian]{Chao Qian}
\address[C.~Qian]{School of Mathematics and Statistics, Beijing Institute of Technology, Beijing
100081, P. R. China}
\email{6120150035@bit.edu.cn}

\author[Z.~Z.~Tang]{Zizhou Tang}
\address[Z.~Z.~Tang]{Chern Institute of Mathematics $\&$ LPMC, Nankai University, Tianjin 300071, P. R. China}
\email{zztang@nankai.edu.cn}
\thanks{This project was partially supported by the NSFC (No.~12371048, No.~12571049), the Fundamental Research Funds
for the Central Universities, the National Key R\&D Program of China (Grant No.~2024YFA1013201), the Natural Science
Foundation of Chongqing (Grant No.~CSTB2024NSCQ-LZX0040), the Special Project of Chongqing Municipal Science and Technology
Bureau (Grant No.~2025CCZ015), and the Nankai Zhide Foundation.
}


\newcommand{\rev}[1]{\leavevmode\ignorespaces}
\newcommand{\revcont}[1]{\leavevmode\ignorespaces}
\newcommand{\revend}{}

\begin{document}

\begin{abstract}
\rev{01}
The main result of this paper is that every complex structure on $S^6$
can be covered by minimum $4$ contractible or disconnected holomorphic charts. Four suffice with domains that
are interiors of smooth closed balls and with charts extending across their boundaries. The same statements hold after any finite sequence of point blow-ups. In particular, they hold
for uncountably many pairwise non-biholomorphic non-K\"ahler structures
on $\CP^3$.
\revend

We answer affirmatively a question of Forn{\ae}ss and Stout posed in 1982. Actually,
a basis of biholomorphic ball neighborhoods is constructed for finite
configurations of closed balls joined by planar arcs. As an application,
every compact connected complex surface can be covered by $8$ ball
domains and every compact connected  complex threefold by $12$.
We also give bounds for the number of holomorphic charts in higher dimensions.
\end{abstract}
\maketitle

\section{Introduction}\label{sec1}

Two stereographic projections cover the smooth sphere.
How many holomorphic charts are needed if the sphere carries a
complex structure?

\begin{defn}\label{defn:charts}
A holomorphic chart on a complex $n$-fold $X$ is a biholomorphism from an open set
$U\subset X$ to an open subset of $\C^n$. Denote the least number of holomorphic charts
covering $X$ by $N(X)$, allowing disconnected domains. Use
$\NC,\NA,\NT,\NB$ when the domains must be connected, connected
and categorical, contractible in themselves, or biholomorphic to
the unit ball $\mathbb B^n$, respectively. A domain of the
last kind is called a \emph{ball domain}. A set is categorical
if its inclusion in $X$ is null-homotopic. Write $\cat$ for the
least size of a categorical open cover. Use $\infty$ if no finite
cover exists. Thus
\begin{equation}\label{eq:hierarchy}
       N\le\NC\le\NA\le\NT\le\NB,\qquad \cat\le\NA .
\end{equation}
\end{defn}

Our main result is the four-chart theorem for $S^6$.

\begin{thm}\label{thm:four-charts}
Let $X$ be a complex manifold diffeomorphic to $S^6$. Then
\begin{equation}\label{eq:four-charts}
                   N(X)=\NC(X)=\NA(X)=\NT(X)=4 .
\end{equation}
The domains may be chosen as interiors of smooth closed $6$-balls
with charts extending across their boundaries. For every ordered four-chart
cover $(U_0,U_1,U_2,U_3)$, the homology group
$H_3(U_0\cap U_1\cap U_2\cap U_3;\Z)$ has a distinguished
class of infinite order mapping to zero in each triple intersection.
\end{thm}

The proof applies to any complex structure on $S^6$,
independently of the constructions in \cite{AC26,En26,Vi26}.
Every proper open subset of $X$ is categorical since its inclusion
factors through a punctured sphere. Thus $\NC(X)=\NA(X)$ and
$\cat(X)=2$.

The last assertion of Theorem~\ref{thm:four-charts} follows
directly from the intersection formula in
Theorem~\ref{thm:period}, which expresses
$\int_X c_3(TX)=2$ as the period of a holomorphic three-form
over the distinguished class.
This also yields the lower bound $N(X)\ge4$.

\rev{02}For connected charts the proof of the upper bound ends in
Section~\ref{sec4}. One chart contains a thickening of the
three-skeleton and three more cover the rest.
To obtain four charts with smooth ball closures we use a different
construction in Section~\ref{sec:poles}.\revend{}
View $S^6$ as the suspension of $S^5$. One chart joins the poles
along a thickened angular two-skeleton. Two more cover the directions
near the three- and four-faces. For the last chart we compress the
images of the remaining sectors into cones and glue the embeddings
with their first jet fixed at the north pole.

\subsection*{Point blow-ups}
\rev{03}Let $X_0=X$ and $X_{j+1}=\Bl_{p_j}X_j$, where $p_j$ is any
point of $X_j$. Theorem~\ref{thm:blowups} implies
\[
             N(X_r)=\NC(X_r)=\NA(X_r)=\NT(X_r)=4
             \qquad(r\ge0).
\]
The proof uses a general construction for a point blow-up in
dimension $n\ge2$. It applies even when the center lies on a
previous exceptional divisor.

The four affine charts of standard $\CP^3$ form a minimal cover
by Corollary~\ref{cor:multiplicity}, since $\int_{\CP^3}c_1^3=64$. The first blow-up $X_1$ is
diffeomorphic to $\CP^3$ and is non-K\"ahler. Huckleberry, Kebekus
and Peternell \cite{HKP00} distinguished blow-ups by the orbits
of their centers. Using a local section of Engel's fibration
\cite{En26}, we obtain a proper holomorphic submersion over a disc
whose fibers are pairwise non-biholomorphic non-K\"ahler examples, diffeomorphic to $\CP^3$, with minimum $4$ charts (see Corollary \ref{cor:family}).\revend

\subsection*{Biholomorphic balls}
A smooth ball in a coordinate chart need not be biholomorphic to
the unit ball. In 1982 Forn{\ae}ss and Stout
\cite[p.~24, after Lemma~1]{FS82} asked whether two closed unit
balls centered at $0$ and $4e_1$, together with the segment joining
their centers, have a neighborhood basis of domains biholomorphic
to the unit ball. Our answer is affirmative and allows unequal
radii and planar joining arcs.

\begin{thm}\label{thm:chains}
Let $P\subset\C$ consist of finitely many pairwise
disjoint closed discs $\overline\Delta(c_j,r_j)$ joined by finitely
many simple piecewise smooth arcs meeting the discs only at their
ends. Suppose $P$ and $\C\setminus P$ are connected. For $n\ge1$
the compact set
\[
  (P\times\{0\})\ \cup\
     \bigcup_j\big(c_je_1+r_j\overline{\mathbb B}^{\,n}\big)
                               \ \subset\ \C^n
\]
has a neighborhood basis of ball domains.
\end{thm}

We adapt the Roper--Suffridge extension \cite{RS95} to unequal
radii by a holomorphic weight. In a connected complex manifold of
dimension at least two this construction allows us to enclose any
finite family of disjoint closed coordinate balls in a single ball
domain.

Next, we apply Theorem \ref{thm:chains} to give local and global bounds for covers by ball domains.

\begin{thm}\label{thm:ball}
\rev{04}Let $n=2$ or $3$. Every compact subset of a connected coordinate domain
$V$ of complex dimension $n$ is covered by $2n$ ball domains
contained in $V$. This bound is sharp under the containment
requirement. Every compact connected complex $n$-fold $X$ satisfies
\[
                     n+1\le\NB(X)\le 4n .
\]
\end{thm}

\revcont{04}The upper bounds are $8$ for complex surfaces and $12$ for complex threefolds.
In particular, $4\le\NB(X)\le12$ for every complex $S^6$.
\revend

\subsection*{Higher dimensions}
A complex frame on a skeleton is a continuous trivialization
of the restricted complex tangent bundle. By cellular approximation,
its existence is independent of the triangulation. We establish upper bounds
in higher dimensions in terms of the complex tangent
bundle and the degree of connectivity of the manifold.

\begin{thm}\label{thm:compact}
Let $X$ be a compact connected complex $n$-fold,
$n\ge3$, and $1\le k\le n-1$.
\begin{enumerate}
\item If $TX$ has a complex frame on the $k$-skeleton, then
$\NC(X)\le 2n-k+1$.
\item If $\pi_j(X)=0$ for $1\le j\le k$, then $\NT(X)\le 2n-k+1$.
\end{enumerate}
In \textup{(ii)} the domains may be chosen with smooth closed ball
extensions as in Theorem~\ref{thm:four-charts}. Without a higher
connectivity assumption $\NT(X)\le2n+1$. On a compact connected
complex surface $\NC(X)\le4$ and $\NT(X)\le5$.
\end{thm}

For example, the following bounds use integral Chern classes.
\[
 \begin{array}{ll}
  \text{All }X\ (n\ge3) & \NC(X)\le 2n,\\
  c_1=0 & \NC(X)\le 2n+1-\min(3,n-1),\\
  c_1=c_2=0 & \NC(X)\le 2n+1-\min(5,n-1).
 \end{array}
\]
For $n\ge3$ an $(n-1)$-connected $X$ needs at most $n+2$
contractible charts.
In particular $5$ charts suffice on $S^3\times S^3$ with any complex
structure. The special suspension argument saves one more on $S^6$.

\subsection*{Torus families}
The regular part of Engel's fibration of $S^6$~\cite{En26}
leads us to consider holomorphic families of complex tori over
punctured Riemann surfaces.

\begin{thm}\label{thm:torus}
Let $f:Y\to B$ be a proper holomorphic submersion with
fibers complex tori of dimension $d\ge1$. Let $B$ be a compact
connected Riemann surface with a nonempty finite set removed and
$\pi_1(B)\ne1$. Then
\[
                 \cat(Y)=\NA(Y)=\NT(Y)=2d+2.
\]
If the period lattice has a primitive subsystem of rank $r$ whose
basis vectors are complex-linearly independent in every fiber,
then $\NC(Y)\le2d-r+2$. Over a sufficiently small disc $D$,
with $Y_D=f^{-1}(D)$,
\[
       \NC(Y_D)\le d+1,\qquad
       \cat(Y_D)=\NA(Y_D)=\NT(Y_D)=2d+1 .
\]
\end{thm}

This paper is organized as follows. After the intersection formula
in Section~2, we develop the handle
construction in Sections~3 and~4 and complete the four-chart proof
in Section~5. Sections~6 and~7 treat ball covers and torus families,
respectively.

\section{Chern numbers as periods on the common intersection}
\label{sec:period}

We use the complex orientation on $X$. Orient the standard simplex
$\Delta^n$ by $dt_1\wedge\cdots\wedge dt_n$, where
$t_0=1-\sum_{i=1}^n t_i$. Give $c_j$ weight $j$.

The following intersection formula gives the lower bound in
Theorem~\ref{thm:four-charts}.

\begin{thm}\label{thm:period}
Let $U_0,\ldots,U_n$ be an ordered open cover of a compact complex
$n$-fold $X$, $n\ge1$. Let $E$ be a holomorphic vector bundle on $X$
with a holomorphic connection $\nabla_i$ on each $U_i$, and let $P$
be a Chern polynomial homogeneous of weight $n$. On $U=\bigcap_{i=0}^n U_i$
there is a holomorphic $n$-form $\omega_P$ such that
\begin{equation}\label{eq:intersection}
        \int_{\chi^{-1}(t)}\omega_P=\int_X P(E)
\end{equation}
for every smooth subordinate partition $\chi$ and every regular
value $t$ in the open simplex. The fiber is oriented with the
base directions first. In particular, if the right side is nonzero,
each such fiber represents a class of infinite order in $H_n(U;\Z)$.
The class depends only on the ordered cover and maps to zero when
any one of the sets is omitted from the intersection.
\end{thm}

\begin{proof}
\step{The integral class}
For any regular interior value $t$, the fiber $Z=\chi^{-1}(t)$ is a compact oriented real $n$-manifold
in $U$, possibly empty. Interpolate linearly between two partitions
and join their regular values by a smooth path $t_s$ in the open
simplex. The map
\[
 X\times[0,1]\longrightarrow \big\{u\in\R^{n+1}:\textstyle\sum_i u_i=0\big\},
 \qquad (x,s)\longmapsto\chi_s(x)-t_s
\]
is transverse to zero at the ends. In the interior we can vary $t_s$
in every direction in the affine span of the simplex. Relative
transversality \cite{Hirsch} therefore gives transversality everywhere
after a small perturbation of the path fixing its ends. The zero set
is a compact oriented $(n+1)$-dimensional bordism. Its projection
lies in $U$ since all coordinates of $t_s$ are positive. Hence the
two fibers are homologous in $U$. A permutation acts on the oriented
simplex by its sign, so an odd permutation reverses $[Z]$.

To omit $U_i$, hold $\chi$ fixed and move $t$ across the opposite
face to a point with $t_i<0$ in the affine span, keeping all other
coordinates positive. These open constraints persist under the
relative perturbation. The resulting bordism ends at the empty set
and projects into $\bigcap_{j\ne i}U_j$.

\step{The curvature identity}
Let $\mathcal P$ be the symmetric polarization of the normalized
Chern--Weil polynomial, so $\mathcal P(A,\ldots,A)=P(A)$.
On $U$ put $B_i=\nabla_i-\nabla_0$ and
\[
 \omega_P=(-1)^{n(n-1)/2}\mathcal P(B_1,\ldots,B_n).
\]
This is a global holomorphic top form, hence closed. In a local
holomorphic frame write $\nabla_i=d+A_i$. For any finite cover
with such connections the curvature of $\sum_i\chi_i\nabla_i$
satisfies
\[
 F^{0,2}=0,\qquad F^{1,1}=\sum_i\bd\chi_i\wedge A_i,\qquad
 P(F)=P(F^{1,1}).
\]
The summands extend by zero and the last identity follows by
bidegree. Wherever at most $n$ weights are positive, the
$\bd\chi_i$ span at most $n-1$ dimensions, since they sum to zero
and $d\chi_i=0$ at a zero of $\chi_i$. Thus $P(F)$ vanishes there.

For our $n+1$ sets it remains to integrate over
$V=\chi^{-1}(\inter\Delta^n)\subset U$. Substituting
$F^{1,1}=\sum_{i=1}^n\bd\chi_i\wedge B_i$ gives
\[
 P(F)=n!\,d\chi_1\wedge\cdots\wedge d\chi_n\wedge\omega_P .
\]
Terms with a repeated index vanish. The $n!$ remaining terms agree
by symmetry of $\mathcal P$ on two-forms. Moving the $B_i$ past the
subsequent $\bd\chi_j$ gives $n(n-1)/2$ sign changes. The $(1,0)$
parts of $d\chi_i$ drop out by degree.

\step{Integration over the fibers}
The restriction $\chi:V\to\inter\Delta^n$ is proper since $X$ is
compact. At its critical points the displayed wedge of the $d\chi_i$
vanishes. On the regular locus $V_{\rm reg}$ take a nonnegative locally finite
partition of unity $\{\lambda_\alpha\}$ subordinate to submersion
charts. We may integrate term by term in these charts, since
\[
 \sum_\alpha\int_{V_{\rm reg}}|\lambda_\alpha P(F)|
      =\int_{V_{\rm reg}}|P(F)|\le\int_X|P(F)|<\infty .
\]
Here $|P(F)|$ denotes the absolute density of the smooth top form.
In each chart Fubini's theorem integrates first in the fiber
directions. The critical values have measure zero by Sard's theorem,
and over each regular value the partition sums to one on the whole
fiber. Thus
\[
 \int_X P(E)=n!\int_{\inter\Delta^n}
       \left(\int_{\chi^{-1}(t)}\omega_P\right)dt_1\cdots dt_n .
\]
The bordism above and closedness of $\omega_P$ give the same inner
integral for all regular values, even in different components of the
regular value set. The simplex has volume $1/n!$, proving
\eqref{eq:intersection}. A closed form pairs trivially with torsion.
\end{proof}

\begin{cor}\label{cor:overlap}
For a complex six-sphere $X$, one has $N(X)\ge4$. In any ordered
four-chart cover the class above has period $2$ for $\omega_{c_3}$.
\end{cor}
\begin{proof}
Use the flat coordinate connections on $TX$. Since
$\int_X c_3(TX)=\chi_{\rm top}(S^6)=2$, the pointwise vanishing
criterion above excludes three charts, and \eqref{eq:intersection}
gives the period for four. The indices in Theorem~\ref{thm:four-charts}
specify the order used to orient $Z$. Without this order the class
is determined up to sign.
\end{proof}

\begin{prop}\label{prop:product}
For compact complex manifolds with $\dim_\C(X\times Y)>0$,
$N(X\times Y)\le N(X)+N(Y)-1$.
\end{prop}
\begin{proof}
Shrink minimal covers of sizes $l,m$ to relatively compact open
subsets still covering, so their coordinate images are bounded.
Write $a_i(x),b_j(y)$ for the partial sums of subordinate partitions
in the given orders, starting with $a_0=b_0=0$. For fixed $0<t<1$
the open pieces
\[
 \{(x,y):a_{i-1}(x)<t<a_i(x),\ b_{j-1}(y)<t<b_j(y)\}
\]
are disjoint and lie in product charts. Translate their bounded
images apart in $\C^{\dim_\C(X\times Y)}$ to obtain one chart on
their union. This uses the positive dimension of the product and
the convention in Definition~\ref{defn:charts} allowing disconnected
domains. Any $l+m-1$ distinct choices of
$t$ suffice, since at most $l+m-2$ interior breakpoints occur at
any pair $(x,y)$.
\end{proof}

For two sets of two points the product needs four charts, whereas
$2+2-1=3$, since a chart in dimension zero contains at most one point.

\begin{cor}\label{cor:multiplicity}
If a compact complex $n$-fold has a nonzero Chern number, every
finite chart cover has at least $n+1$ members with a common point.
\end{cor}
\begin{proof}
Use the flat coordinate connections on $TX$ and the pointwise
vanishing criterion in the proof of Theorem~\ref{thm:period}.
\end{proof}

For complex six-spheres $X_i$ and standard projective spaces,
Proposition~\ref{prop:product}, Theorem~\ref{thm:four-charts} and
the affine covers give the upper bound in
\[
 N\left(\prod_{i=1}^a X_i\times\prod_{j=1}^b\CP^{d_j}\right)
      =3a+\sum_jd_j+1 .
\]
The top Chern number is $2^a\prod_j(d_j+1)$, so
Corollary~\ref{cor:multiplicity} gives the reverse bound.

\section{Totally real handles and first-order approximation}\label{sec3}

Write $\Op K$ for an open neighborhood of $K$, allowed to shrink.
A \emph{Stein compact} is a compact set with a basis of Stein neighborhoods.
We regard $TX$ as a complex bundle via $J$. A submanifold $D$ is
\emph{totally real} if $TD\cap JTD=0$.

\subsection{Strongly pseudoconvex handle neighborhoods}
\label{subsec:handle-neighborhoods}

Let $W$ be a compact domain, possibly disconnected, in a complex
$n$-fold $X$, with real analytic strongly pseudoconvex boundary and
a smooth strictly plurisubharmonic function near $W$ (for instance
$|P|^2$ in a chart $P$). A disc embedded in $X\setminus\inter W$
is \emph{neat} if its intersection with $\partial W$ is transverse
and equals its boundary.

\begin{lem}\label{lem:handle}
Let $n\ge2$. Finitely many disjoint neat discs of dimensions
$1\le k\le n$, $(k,n)\ne(2,2)$, can be made real analytic, totally real and normally
attached along isotropic spheres by an arbitrarily $C^0$-small
isotopy through disjoint neat embeddings.

For the resulting discs, $K=W\cup\bigcup D$ is a Stein compact.
It has arbitrarily thin compact neighborhoods $H$ with smooth
strongly pseudoconvex boundary and Stein interior. The inclusion
$K\hookrightarrow H$ is a homotopy equivalence and $H$ is ambiently
isotopic to a rounded handle thickening. The changes are supported
near the discs and in an arbitrarily small boundary collar.
If $K$ lies in a chart, $\partial H$ may be taken real analytic.
\end{lem}

\begin{proof}
\step{Preparation and coordinates}
Measure normality in the Levi metric of a real analytic strictly
plurisubharmonic defining function $\rho$ near $\partial W$. One may
take $\rho=s+As^2$ for signed distance $s$ in an analytic metric
\cite[Example~8.23]{CE07} and $A$ large. For a disc attached to
one component, \cite[Lemma~3.1]{FS07} applied to the interior of that
component gives the stated isotopy, including at $k=n\ge3$.
For an arc joining different components, use the analytic collar
generated by $N=\nabla_{g_\rho}\rho/|\nabla_{g_\rho}\rho|_{g_\rho}^2$,
where $g_\rho$ is the Levi metric. Then $d\rho(N)=1$ and
$d\rho(JN)=0$. Using $\rho$ as the collar parameter, straighten each
end along a flow line of $N$ by cutting off the tangential displacement.
Approximate the slightly extended arc in $C^1$ by a real analytic
arc matching its first jets at both original endpoints
\cite[Theorem~8.22]{CE07}. Short geodesic interpolation preserves
neatness and embeddedness. All isotopies fit in disjoint neighborhoods.
In particular $JTD\subset T\partial W$ along $\partial D$.

Use holomorphic coordinates along each core as in
\cite[Lemma~7.26]{CE07}. With $u=(\IM z_1,\ldots,\IM z_k)$, $v$ the
remaining real coordinates, $R=|u|$, $r=|v|$ and $\theta=u/R$, one has
\[
 D=\{v=0,\ R\le1\},\qquad
 W=\{R\ge g(\theta,v)\}\ \text{near }\partial D,\qquad
 g(\theta,0)=1,\quad d_vg(\theta,0)=0.
\]
Indeed, choose analytic lifts $e_a$ of a frame of
$TX|_D/(TD\oplus JTD)$ by approximating smooth lifts. For $\nu$ the
image of the radial field on the parameter disc, set
$\ell=d\rho-i\,d\rho\circ J$. Subtract $b_a\nu$ from $e_a$, where
$b_a$ extends $\ell(e_a)/\ell(\nu)$ analytically from the sphere
(harmonic extension with analytic boundary regularity, or linear
interpolation for an arc). The adjusted fields and their $J$-images
are tangent to $\partial W$ there. Thicken the parametrization in
the real directions of these fields by an analytic exponential map
and complexify. The complex differential is invertible along $D$,
so compactness and injectivity on $D$ give coordinates after shrinking.
The tangencies give the asserted first jet.

\step{A common profile in all indices}
We give details of the rounding, following the construction of
\cite[Chap.~7]{CE07}. First lower $g$ by a small $d>0$ times a fixed
cutoff equal to one near $r=0$. This preserves strong pseudoconvexity.
There replace $g-d$ near zero by $g_*=1-d+4r^2$. Interpolate with a
cutoff $\chi(r)$ on a sufficiently long logarithmic interval so that
$r|\chi'|+r^2|\chi''|$ is arbitrarily small. Since $g_*-(g-d)=O(r^2)$,
the cutoff errors in the Hessian are small and the new graph stays
below $g$ on the inner region if its radius is small compared with
$\sqrt d$. At $r=0$ the two defining functions (graph height minus
$R$) have equal first jets and positive Levi forms on the common
complex tangent, directly for $g_*-R$. Hence the interpolated boundary
is strongly pseudoconvex by compactness.

Choose $b>0$ in the model region with $4b^2<d/2$. For
$0<\delta\ll b$ replace the graph on $\delta<r<b$ by
\[
 R=\phi(r)=1-d+4r^2-\int_r^b
       \frac{\beta(s/b)}{\sqrt{\log(s/\delta)}}\,ds,
\]
where $0\le\beta\le1$ is smooth, one on $[0,1/2]$ and zero near
$[1,\infty)$. Join it to $r=\delta$ for $R\le\phi(\delta)$.
The integral at $\delta$ tends to zero by splitting at $2\delta$
and using dominated convergence on the upper interval, so $R>1/2$
on the graph. Since $\phi(r)<1-d/2$ on the modified part, this
rounding retains the original $W$ and the core. On $[b/2,b]$ it is
a $C^2$-small perturbation of the model for fixed $b$.

For $\delta<r\le b/2$ put $p=\phi'=8r+(\log(r/\delta))^{-1/2}$.
On a complex tangent line with real orthonormal basis $\xi,J\xi$ let
$h$ be the sum of the squares of $dr$ on this pair. Orthogonal
projection of $\nabla r$ to the hyperplane normal to
$p\nabla r-\nabla R$ gives $h\le(1+p^2)^{-1}$. The sum of squared
$u$-projections is at most one since the $u$-space is orthogonal to
its $J$-image. Thus the corresponding sum for $v$ is at least one.
Since $D^2r=(\mathrm{pr}_v^*g_{\rm eucl}-dr\otimes dr)/r$
and similarly for $R$, the Hessian trace of $\phi(r)-R$ on the line is at least
\[
 p'h+\frac p r(1-h)-\frac1R
 \ \ge\ \min\left\{\frac p r,\frac{p'+p^3/r}{1+p^2}\right\}-\frac1R>0.
\]
Indeed $p'=8-(p-8r)^3/(2r)$ and $p\ge8r$ imply
$p'+p^3/r\ge8+p^3/(2r)\ge8+4p^2$. The trace is therefore
at least $4-1/R>2$, independently of the index $k$.

At the cylinder the inverse $r=q(R)$ has $q'\to0$ and
$q''=-p'/p^3\to1/(2\delta)$. Extend $q$ by $\delta$. On the common
complex tangent at the join, $dr$ vanishes and the sum of squares
of $dR$ is at most one. Thus both limiting Hessian traces of $r-q(R)$
are at least $1/(2\delta)$. Fix $\delta$ and mollify $q$ near
the join, cutting off in smooth regions. Since $q'$ is continuous,
the mollified second derivative averages the bounded one-sided
second derivatives, with no point mass at the join. The tangent
planes converge uniformly by $C^1$ convergence, so the traces stay
positive for a sufficiently small mollification radius.
The cylinder itself has strictly plurisubharmonic defining function
$r^2-\delta^2$.

\step{Smooth type and Stein interiors}
The field $Z=-u\,\partial_u+v\,\partial_v$ points outwards on all
these boundaries. On the original and modified graphs this follows
from $R+r\partial_r g>0$, on the profile from $R+r\phi'>0$, and
on the cylinder from $Zr=r$. It persists after smoothing. Cut the model at $R=1+c$ inside $W$ and at $r=b'$ beyond
the changes, choosing $b'$ sufficiently small for $c>0$.
Adjoin to $W$ the tube $r\le\delta'$, $R\le1+c$ with
$0<\delta'\ll\delta$. Its end lies in $\inter W$. Round the joint
by a smooth minimum of the face functions. This smaller thickening
has the same transversality and fits inside the new one by the
strict lowering near $r=0$. Each orbit $(e^{-t}u,e^tv)$ meeting either boundary
crosses both exactly once. Backwards it reaches the inner cut or
tends to the origin. Forwards it reaches $r=b'$ where the domains
agree, and all crossings are outward. The smooth crossing times
coincide near the outer cut. Interpolating them gives a boundary
isotopy that extends to an ambient isotopy supported in the model.
Collapsing the intervening segments gives a deformation retraction
onto the smaller thickening. The product handle description then
gives the homotopy equivalence with $K$. Add a small outward collar
to put $K$ in the interior.

Extend the function near $W$ smoothly to $h$ near $K$. On each
disc interior let $s_D$ be squared normal distance and $\chi_D\ge0$
a tubular cutoff vanishing near $W$ and one on the part of the disc
where $h$ fails to be strictly plurisubharmonic. Along $D$ the Levi
form of $\chi_Ds_D$ is $\chi_D$ times that of $s_D$, positive definite
where $\chi_D>0$ by total reality. Hence $h+A\sum\chi_Ds_D$ is strictly
plurisubharmonic near $K$ for $A$ large. On sufficiently thin
thickenings its regularized maximum in a collar with
$-\log(-\rho_H)-C$, for a strictly plurisubharmonic defining function
$\rho_H$ and $C$ large, gives a strictly plurisubharmonic exhaustion.
The interiors are Stein. In a chart we may finally approximate
$\rho_H$ in $C^2$ on a boundary collar by analytic functions, e.g. by
Gaussian convolution after cutoff. The new boundary is a small normal
graph and retains all the required properties.
\end{proof}

\subsection{Approximation of full first derivatives}
When $\dim_{\R}D<n$, the derivative of a map on $D$ determines
its complex-linear extension only on $TD\oplus JTD$. We also need
control in the complementary directions to retain the prescribed
frame along the core.

\begin{lem}\label{lem:approx}
Let $K=W\cup\bigcup D$ be a Stein compact in a complex $n$-fold,
where $W$ is a smooth compact domain, possibly disconnected, and
the $D$ are finitely many disjoint neat smooth totally real discs. Let
$u:K\to\C^n$ be continuous and injective and $L:TX|_K\to\C^n$
a continuous field of complex-linear isomorphisms. Suppose both
are smooth on each disc, $L|_{TD}=d(u|_D)$, and $(u,L)=(u_0,du_0)$
near $W$ in $K$ for a holomorphic map $u_0$ on $\Op W$. For every
$\epsilon>0$ there is a holomorphic embedding $F:\Op K\to\C^n$ with
$\|F-u\|_K+\|dF-L\|_K<\epsilon$ in fixed Hermitian metrics.
\end{lem}

\begin{proof}
We adapt the proof of \cite[Sect.~6.1, Theorem~20]{FFW20}.

\step{Localization}
Choose $U\supset W$ where the given jet agrees on $K$ with that
of $u_0$. By \cite[Sect.~6.1, Lemma~2]{FFW20} some Stein neighborhood
$\Omega$ of $K$ has the $\mathcal O(\Omega)$-hull of $W$ in $U$.
Take an $\mathcal O(\Omega)$-convex compact neighborhood of that
hull in $U\cap\Omega$ and a smooth cutoff $\chi$ supported in its
interior, one near $W$. Oka--Weil and Cauchy estimates give
$g\in\mathcal O(\Omega,\C^n)$ arbitrarily close to $u_0$ in $C^1$
on $\supp\chi$.

On a disc choose a smooth complex complement $E$ to $TD\oplus JTD$.
Extend $d\alpha$ complex linearly from $TD$, by zero on $E$, to
$\lambda(\alpha)$. For jets with $B|_{TD}=dv$ use the product rule
\[
 \alpha\cdot(v,B)=(\alpha v,\alpha B+v\otimes\lambda(\alpha)).
\]
Replace $(u-g,L-dg)$ by its product with $1-\chi$ on the discs
and by zero on $W$. The error is arbitrarily small since $\chi$
is fixed. A partition of unity with the same rule splits the
remaining jet into jets supported on small interior patches, since
the extended differentials of the partition sum to zero there.

\step{Local approximation and gluing}
In a coordinate patch thicken a $k$-disc using a complex frame $e_j$
of $E$ by $(y,t)\mapsto y+\sum_{j=1}^{n-k}t_je_j(y)$, $t_j$ real.
Along $t=0$ the tangent is a real form of $TX$, so small patches
are embedded totally real $n$-manifolds. Take a closed graph ball
$T$ as in \cite[Sect.~6.1, Proposition~2]{FFW20}, choosing coordinates
with horizontal tangent at the center. Take $T$ so small that
a neighborhood of $T$ meets $K$ only in the chosen disc patch and
$K\cap T$ is the slice $t=0$ of $T$. This is possible since the
patch lies in the disc interior and the thickening is embedded.
Choose the partition above subordinate to the relative interiors
of these slices, with each localized jet compactly supported there.
On $T$ extend such a jet by the function
\[
 \widehat v(y,t)=\theta(t)\left(v(y)+\sum_j t_jB_y(e_j(y))\right),
\]
where $\theta=1$ near zero and the support is compact in $\inter T$.
For $k=n$ take $\widehat v=v$. Its tangential derivative along $t=0$
is the restriction of $B$. The cited proposition gives holomorphic
$f_\nu$ converging to $\widehat v$ in $C^1(T)$ and to zero uniformly
on a fixed ambient neighborhood of $\partial T$. Restriction of
complex differentials to the real tangent of $T$ has uniformly
bounded inverse by compactness and total reality. Thus
$(f_\nu,df_\nu)\to(v,B)$ uniformly on $D\cap T$.

Cut the patch just inside $\partial T$, leaving an overlapping
strip in that ambient neighborhood disjoint from the support.
Thicken the two pieces to open sets covering $K$, with the inner
set meeting $K$ only in $D\cap T$ and the outer set missing the
support. Since the closures of the pieces meet only in the strip,
the overlap of the open sets can be kept in the same neighborhood.
Intersect with a fixed Stein neighborhood of $K$ in their union to
get $\Omega_1,\Omega_0$. By Cartan's Theorem~B and Mayer--Vietoris,
the difference map from $\mathcal O(\Omega_0)\oplus\mathcal O(\Omega_1)$
to $\mathcal O(\Omega_0\cap\Omega_1)$ is onto, hence open in the
Fr\'echet topologies. Passing to a subsequence, write $f_\nu=a_\nu-b_\nu$
on the overlap with both corrections tending to zero on compacta.
Glue $a_\nu$ to $f_\nu+b_\nu$. Cauchy estimates on a finite relatively
compact refinement give convergence of the corrected jets on $K$.
Sum the finitely many approximants and add $g$.

\step{Injectivity}
In finitely many local coordinates close $p,q\in K$ admit a path
in $K$ of length $\le C|p-q|$. At a joint, straighten the transverse
pieces to a half-space and a half-plane on the opposite side.
For points in different pieces project the latter point to the
joint and continue by a segment. Coordinate changes are uniformly
bi-Lipschitz on smaller patches. For a common modulus of continuity
$\omega$ of the matrices of $L$, integration gives
\[
 |F(q)-F(p)-L_p(q-p)|\le
 C\bigl(\|dF-L\|_K+\omega(C|p-q|)\bigr)|p-q|
\]
in the corresponding coordinate norms. Choose the distance threshold
and then the error so the coefficient is below half the minimum
singular value of $L$. The remaining pairs are separated by compactness
and injectivity of $u$. Thus $F$ is injective on $K$ with invertible
differential. Collisions arbitrarily near $K$ would limit to a single
point of $K$, contradicting local invertibility there.
\end{proof}

\begin{lem}\label{lem:isotopy}
Let $K=W\cup\bigcup D$ be as in Lemma~\ref{lem:approx},
$M\subset X$ open containing $K$, and $P:M\to\C^n$ a diffeomorphism.
An isotopy $f_t$ of the discs starting at $P|_D$,
fixed on attaching collars, with disjoint images and interiors
outside $P(W)$, can be realized by an isotopy of $P$ fixed near $W$
with any prescribed smooth path of real isomorphisms $L_t$
starting at $dP$, fixed on those collars and extending $df_t$.
If $(P,dP)|_K=(u,L)$ in Lemma~\ref{lem:approx}, then for every
sufficiently close approximant $F$ there is an isotopy $P_t$ of $P$
agreeing with $(1-t)P+tF$ on a common neighborhood of $K$.
This second isotopy need not fix a neighborhood of $W$.
On $K$ we have $dP_t=(1-t)dP+t\,dF$.
If only $P|_K=u$ and $dP|_W=L|_W$ hold, the first assertion with
$f_t=P|_D$ suffices whenever the specified derivative path ends
at $L$ on the discs.
\end{lem}

\begin{proof}
In tubular coordinates $\Phi(y,\eta)$, with normal variable in a
complement of $TD$, use
\[
 Q_t(\Phi(y,\eta))=P(\Phi(y,\eta))+f_t(y)-f_0(y)+(L_t(y)-dP_y)\eta.
\]
This equals $P$ over the collars and has the required first jet.
For the second assertion take $Q_t=(1-t)P+tF$. The injectivity
estimates above hold uniformly in $t$. In either case the inverse
function theorem for $(t,x)\mapsto(t,Q_t(x))$ and compactness
give embeddings on a common neighborhood of the compact set.
Multiply $\dot Q_t\circ Q_t^{-1}$ by a cutoff pushed forward from
that neighborhood, one near the moving compact part, and extend
by zero. Its compactly supported flow realizes the isotopy.
In the first case the moving parts stay uniformly away from $P(W)$.
\end{proof}

\subsection{Merging coordinate balls along a tree}

\begin{lem}\label{lem:connect-balls}
In a connected complex $n$-fold $Y$, $n\ge2$, let $K_1,\ldots,K_N$
be disjoint smoothly embedded closed $2n$-balls, each in a chart
$(U_i,z_i)$. Their union lies in the interior of a smooth closed
ball admitting a chart on a neighborhood.
\end{lem}

\begin{proof}
Shrink the $U_i$ to disjoint neighborhoods. Circumscribe $z_i(K_i)$
by a closed Euclidean ball $B_i$ touching it at $z_i(q_i)$, using
maximum distance from an interior point. The outward radial ray
there is transverse to both boundaries. Take one more small closed
coordinate ball $K_0$ in the complement, with $z_0(K_0)=B_0$ round.
Join the $q_i$ to distinct points of $\partial K_0$ by disjoint
smooth arcs $\gamma_i$ exterior to the $K_i$ and $K_0$ except at
their ends, using radial endpoint segments. The exterior is path
connected by detouring along boundary collars, and relative general
position applies since $2n\ge4$.

The $B_i$ need not lie in $z_i(U_i)$. Form an auxiliary complex
manifold from abstract open balls $B_i^+$ of radii increased by $a>0$
and disjoint open tubes in $Y$ about the arcs extending slightly
past the ends. Choose $a$ so each radial segment has length $>4a$.
In each tube use a longitudinal parameter $s$ equal on the arc to
outward radial length from an endpoint. Take the end strips $s<2a$
in their charts with the cut and a neighborhood of it mapping
outside $\overline{B_i^+}$. Glue the whole part of each strip
mapping into $B_i^+$ by $z_i$. The gluing graph is closed in the
product of the open pieces since no limit in the ball can occur at
the cut. Keep distinct central strips disjoint in the central ball.
Thus the equivalence relation is closed and the quotient map open,
giving a Hausdorff complex manifold. A neighborhood of
$K_*=\bigcup_{i=0}^N K_i\cup\bigcup_i\gamma_i$ in $Y$ identifies
biholomorphically with one there. Indeed, small neighborhoods of
the $K_i$ map into $B_i^+$ and meet the tubes only in end strips.

In the auxiliary manifold the arcs are neat for $W=\bigcup B_i$.
On disjoint neighborhoods of the $B_i$ use squared distance to
the respective centers, minus the squared radii. The arcs already
have analytic normal ends and join different components. Thus the
arc approximation in Lemma~\ref{lem:handle} keeps their endpoint
jets fixed and the arcs inside the identified neighborhood. Their
union with $W$ is a Stein compact. Map the $B_i$ by complex similarities
onto disjoint round balls in $\C^n$ and join the prescribed ends by
disjoint exterior arcs agreeing on short collars with these maps,
as above. Complete the velocity data along each arc to complex
isomorphisms extending the end derivatives. The stabilizer of a
nonzero vector in $\GL(n,\C)$ retracts to $\GL(n-1,\C)$ and is
connected. Lemma~\ref{lem:approx} gives a chart, which pulls
back near the $K_i$ and the prepared arcs. The latter still
attach neatly to the $K_i$. Slightly enlarge the balls and thicken
the arcs to one-handles inside this chart. Each edge of the tree
joins two distinct balls and gives a ball after rounding, as one
sees by shrinking and straightening the attaching discs in boundary
coordinates. This proves the claim.
\end{proof}

\section{Charts on the low-dimensional skeleta}\label{sec4}

Preparing the cores moves the later handles by an ambient isotopy.
Changing a map into $\C^n$ leaves all source sets in place.
The complex structure on $X$ stays fixed.

\subsection{Extending a chart across the low-index handles}\label{subsec:engulf}

First suppose $M\subset X$ is open and diffeomorphic to $\R^{2n}$,
$n\ge3$. Choose an orientation-preserving diffeomorphism
$P:M\to\C^n$ and a smooth complex frame $B:TX|_M\to\C^n$.
Contractibility and connectedness of $\GL^+(2n,\R)$ give a smooth
homotopy $A_t$ of positive real isomorphisms from $dP$ to $B$.

\begin{lem}\label{lem:vertices}
For finitely many prescribed centers the choices can be made with
$P$ holomorphic near a union $W_0$ of sufficiently small disjoint
closed balls in prescribed holomorphic coordinates about them and
\begin{equation}\label{eq:rel-homotopy}
 dP\simeq B\quad\text{through positive real isomorphisms relative to }\Op W_0.
\end{equation}
\end{lem}
\begin{proof}
At each center $c$ realize the specified path $A_t(c)$ as the
differential of an isotopy of $P$ by the target field
$\dot A_t(c)A_t(c)^{-1}(y-P(c))$ cut off in disjoint balls.
In holomorphic coordinates replace the resulting germ by its
complex affine first jet on a smaller ball, interpolating by a cutoff
at radius $r$. The $O(|z|^2)$ remainder gives a $C^1$ change of
order $r$, hence an isotopy through diffeomorphisms by properness
and simple connectivity of the target. Similarly deform $B$ through
complex frames to the new differential near $c$, fixing $B(c)$.

Concatenate the reversed differential path of these map isotopies,
$A_t$, and the frame deformation. At each center the resulting loop
retraces itself up to constant segments. In the new $dP$ frame both
ends are the identity on small closed balls. Contract the loops there
by first shrinking the balls to their centers, then cancelling the
retraced paths. Homotopy extension relative to the ends and smoothing
on slightly smaller balls give \eqref{eq:rel-homotopy}.
\end{proof}

At every stage first prepare the source discs by Lemma~\ref{lem:handle}
and prescribe jets only afterwards. Once a chart is obtained, choose
the next thin domain inside it with real analytic strongly pseudoconvex
boundary. Collars may always be shortened.

\begin{lem}\label{lem:targets}
Suppose $n\ge2$. Let $D$ be a prepared $j$-disc with $1\le j<n$
and $P$ a chart near the old domain $W$. Let $f_0:D\to\C^n$ be
smooth, agreeing with $P$ on a collar and mapping the interior
outside $P(W)$. Let $B$ be a complex frame on $D$ equal to $dP$
on this collar.
One can approximate $f_0$ in $C^0$ by a totally real embedding
$f_1$ with $df_1\simeq B|_{TD}$ through totally real monomorphisms,
relative to a smaller collar. A finite family with disjoint embedded
collars can be made disjoint, still with interiors outside $P(W)$.
\end{lem}

\begin{proof}
Over $f_0$ prescribe the formal derivative $B|_{TD}$, whose columns
are complex independent by total reality. This first-order relation
is open and ample. Fixing all but the last column leaves the complement
of their complex span in $\C^n$, connected with full convex hull.
The relative $C^0$-dense $h$-principle for open ample relations
\cite{Gromov} gives an immersion with the required derivative homotopy,
fixed on a collar. Relative general position gives disjoint embeddings
by $C^1$-small perturbations since $2j<2n$. These preserve the homotopy
class and total reality. Away from the fixed collars compactness gives
the required separation from $P(W)$.

For $j=1,2$ one can instead use relative jet transversality
\cite{Hirsch}. Regular arcs are totally real, and for $j=2$ the
complex lines have codimension $2n-2>2$ in the real Grassmannian.
The derivative homotopy follows from $2(n-j)$-connectivity of the
complex $j$-frame space, since $2(n-j)\ge j$ in these cases.
\end{proof}

\begin{lem}\label{lem:subcrit}
In the setting of Lemma~\ref{lem:vertices}, successive layers of
index $j<n$ in $M$ can be attached retaining a global diffeomorphism
$P$ holomorphic near the new domain and a homotopy $A_t:dP\simeq B$
through positive real isomorphisms to a complex frame, fixed near
that domain.
\end{lem}

\begin{proof}
Suppose the assertion holds on the old domain $W$ and choose collars
where $A_t$ is fixed. Apply Lemma~\ref{lem:targets} to $f_0=P|_D$.
The short straight homotopies to $f_1$ can be perturbed to a simultaneous
isotopy $f_t$ relative to the ends and collars, still exterior off the
attaching spheres. Indeed the equal-time pairs have dimension
$2j+1<2n$ and the rank-drop locus of spatial first jets has codimension
$2n-j+1>j+1$. Off a shorter collar the initial images have
positive distance from $P(W)$, so the straight homotopies and the
perturbations can both be kept in the exterior there.

\step{Matching the paths of derivatives}
Lift the homotopy from $B|_{TD}$ to $df_1$ to complex frames $C_t$
starting at $B$, fixed on the collars, using the frame bundle projection
evaluating on a basis of $TD$. Write $*$ for concatenation.
Trivialize $TD$ over $D$. The paths $(A*C)|_{TD}$ and $df_t$
agree at both ends and throughout the collars. Trim the collars and glue the two maps of
the remaining cylinder $D^j\times[0,1]$ along its boundary. The
resulting $(j+1)$-sphere of real monomorphisms is null-homotopic,
since the real Stiefel manifold of $j$-frames in $\R^{2n}$ is
$(2n-j-1)$-connected and $j+1\le2n-j-1$. This gives a homotopy
between the paths relative to both ends and the collars. Lift it
starting at $A*C$ through the real frame projection, keeping the
same data fixed.
After relative smoothing the final path $L_t$ has
\[
 L_0=dP,\qquad L_1=C_1,\qquad L_t|_{TD}=df_t,\qquad
 L_t\simeq A*C\quad\text{relative to the ends and collars}.
\]

\step{Realization and induction}
Lemma~\ref{lem:isotopy} realizes $(f_t,L_t)$ by an isotopy of $P$
fixed near $W$. Its endpoint has complex differential on
$K=W\cup\bigcup D$. Lemmas~\ref{lem:approx} and~\ref{lem:isotopy}
give a further isotopy to $P'$ holomorphic near $K$, with straight
differential path on $K$. Let $\Gamma$ be the full differential
path from $dP$ to $dP'$. On $K$ let $C'$ be $C$ (constant on $W$)
followed by that last straight path. Then
$\Gamma|_K\simeq (A|_K)*C'$ relative to the ends.

Extend $C'$ to complex frames on $M$ starting at $B$, by homotopy
extension in the $B$ frame since the inclusion of a domain with
neatly attached discs into $M$ is a cofibration. The path $\Gamma^{-1}*A*C'$ from $dP'$ to
a complex frame contracts on $K$ relative to its ends. Extend this
contraction relative to the ends. In the $dP'$ frame the resulting
path is uniformly close to the identity near $K$, with complex endpoint.
A cutoff interpolation to the identity there preserves positive
determinant and the complex endpoint. Smooth relative to a smaller
fixed neighborhood, approximating the endpoint in complex matrices.
Choose the next thin layer in that neighborhood.
\end{proof}

\begin{lem}\label{lem:critical}
In this setting a finite family of disjoint neat $n$-discs can be
prepared so their union with $W$ lies in one chart, connected if
the union is connected.
\end{lem}

\begin{proof}
After Lemma~\ref{lem:handle}, restrict $A_t$ to $TD$ on each disc.
It joins $d(P|_D)$ to the totally real monomorphism $B|_{TD}$ and
is stationary on an open attaching collar. Choose a shorter closed
collar $C_D$ in it and pairwise disjoint open neighborhoods $O_D$
of the compact discs $P(D)$. Then
\[
 P(D\setminus\inter_D C_D)\Subset O_D\setminus P(W),
\]
where the interior is taken relative to $D$. Apply the relative
$C^0$-small $h$-principle for totally real \emph{embeddings}
\cite[Proposition~4.12]{CE07} to $P|_D$, fixing $C_D$. Take the
displacement smaller than the distance of the displayed compact
set to the complement of $O_D\setminus P(W)$. The resulting
embeddings $f_D$ are disjoint with interiors outside $P(W)$.
General position alone
would allow double points in this dimension. Since $TX|_D=TD\oplus JTD$,
the complex jet
$L(v+Jw)=df_D(v)+i\,df_D(w)$ agrees with $dP$ on the collars.
Use $P$ on $W$ and $f_D$ on the discs in Lemma~\ref{lem:approx}.
No ambient extension of the new chart is needed.
\end{proof}

\subsection{Charts from a complex frame}

\begin{lem}\label{lem:connected-low}
Let $n\ge2$. A handlebody built from small closed coordinate balls
by handles of indices at most $k<n$, in order of index, with a complex
frame $B$ of $TX$ over it, admits after preparation and thinning a chart
near it with differential homotopic to the transported frame.
\end{lem}

\begin{proof}
Map the vertex balls to disjoint round balls by complex affine changes
of coordinates. Their derivatives are homotopic to $B$. Transport
frames under source isotopies by a complex connection. During isotopies
preserving the old domain setwise this changes its frame by a homotopy.

Suppose $W$ has a chart $F$ with $dF\simeq B$. Prepare the source
$j$-discs and arrange $B=dF$ on $W$ and short collars by homotopy
extension, shrinking the collars if needed. Put $A=F(W)$,
$E=\C^n\setminus\inter A$. Recovering $\C^n$ from $E$ uses dual
handles of indices at least $2n-j+1$ because $W$ has indices at most
$j-1$. Hence $E$ is connected and for $j\ge2$,
$\pi_{j-1}(E)\cong\pi_j(\C^n,E)=0$. Thus the prescribed collars
extend to smooth disc maps with interiors outside $A$, using an
exterior collar to push off the boundary. For $j=1$ just join the ends.
Apply Lemma~\ref{lem:targets} and lift the derivative homotopies
to complex frames starting at $B$, relative to the collars. This
gives full complex jets homotopic to $B$ relative to $W$ on
$K=W\cup\bigcup D$. Lemma~\ref{lem:approx} gives a chart $G$ near
$K$ with $dG|_K\simeq B|_K$, since a sufficiently close approximation
preserves the homotopy class by straight interpolation.

First shrink the ordinary tubes, fixing their cores pointwise and
preserving $W$ setwise. In neat tubular coordinates $(y,v)$ the
inward radial field $-v\,\partial_v$ is tangent to $\partial W$ on
the end fibers over $\partial D$. Extend it across a collar and
cut it off outside a slightly larger tube, leaving it unchanged
on the tube and its rounding. By compactness a finite time suffices
to bring all the tubes and roundings into the domain of $G$. Perform
the subsequent comparisons and collar adjustments inside the chart
as in Lemma~\ref{lem:transport}.

Write $h_t$ for this isotopy from the identity and
$\tau_{t,x}:T_xX\to T_{h_t(x)}X$ for complex parallel transport
along the track of $x$. The initial shrinking preserves $K$ setwise,
and all subsequent adjustments are supported in $\operatorname{dom}G$.
Hence $h_t(K)\subset\operatorname{dom}G$ for every $t\in[0,1]$.
For $x\in K$ the frames $dG_{h_t(x)}\circ\tau_{t,x}$ therefore give
a homotopy starting at $dG|_K$. Since $dG|_K\simeq B|_K$, it follows
that $dG$ and the transported frame are homotopic on $h_1(K)$.
The inclusion of $h_1(K)$ in the new layer is a homotopy equivalence,
as it is the image of the inclusion of the old domain with its
cores into the rounded thickening. The comparison map to $\GL(n,\C)$
is therefore null-homotopic on the whole layer. This proves the
induction.
\end{proof}

\subsection{Small neighborhoods of the skeleta}\label{subsec:mesh}

Put $m=2n\ge4$ and fix a Riemannian metric on $X$. Here balls are
smoothly embedded closed real $m$-balls.

\begin{lem}\label{lem:small-grid}
Let $X$ be compact and connected and $1\le l<m$. For every $d_0>0$
there are a smooth triangulation $K$ of $X$ and compact smooth domains
$B_0\subset\cdots\subset B_l$ such that
\begin{enumerate}
\item the $i$-skeleton $K^i$ lies in $\inter B_i$ and includes in $B_i$
by a homotopy equivalence. The components of $B_0$ are coordinate balls
of diameter $<d_0$.
\item $B_i$ is obtained from $B_{i-1}$ by one rounded $i$-handle with
core $\sigma\setminus\inter B_{i-1}$ per $i$-simplex $\sigma$. At each
index the handles with their roundings lie in the interiors of disjoint
balls of diameter $<d_0$.
\item $X\setminus\inter B_i$ is covered by $m-i$ families of balls of
diameter $<d_0$, disjoint within each family.
\end{enumerate}
\end{lem}

\begin{proof}
Take a smooth triangulation of mesh $<d_0/4$ \cite{Munkres}. We
verify the disc assertion in (ii) in all dimensions.

\step{Transverse cuts}
Use an auxiliary metric flat in holomorphic coordinates near each
vertex. For each face $F$ let $s_F$ be squared distance to a smooth
extension of its parametrized image across the boundary, using only
the germ near the face. Such extensions exist by smoothness of the
triangulation. Start with small vertex balls and use successively
thinner tubes $s_F\le\delta_i^2$, $\dim F=i$, about the remaining
faces, continued only a short way into the old domain. Round outwards
by the smooth minimum $(a+b-\psi(a-b))/2$ of the old defining function
and the tube function $s_F-\delta_i^2$, where $\psi$ is an even
mollification of absolute value of small width. This agrees with the
minimum off the rounding strip and differentiates to a convex combination
of the face differentials.

In a simplex properly containing $F$ let $y_a\ge0$ be the barycentric coordinates
vanishing on $F$ and $x$ coordinates along $F$. Near the old boundary
use its defining function as one $x$-coordinate, possible by inductive
transversality on $F$ and the inverse function theorem keeping $y$
fixed. For $y=t\theta$, $\sum\theta_a=1$, $\theta_a\ge0$,
\[
 s_F(x,t\theta)=t^2Q_x(\theta)+O(t^3),\qquad Q_x(\theta)>0.
\]
Indeed the normal projection is injective on the transverse directions
by smooth embedding up to the faces. The differentiable expansion
gives positive radial derivative for small $t>0$, uniformly by
compactness. This proves transversality on every incident simplex,
including on the old boundary. The differentials are independent near
the joint, so the rounding preserves transversality. Ambient normal
coordinates with the old defining function as collar parameter similarly
give a disc bundle over the trimmed face with end fibers in the old
boundary, hence a product once the core is known to be a disc.

At each index the compact trimmed faces are disjoint and miss all
nonincident simplices, since common subfaces are in the old interior.
Short continuations, small widths and rounding preserve these separations.
Cut off the tubes inside the old domain. These choices can be made
uniformly for a compact smooth family of metrics by induction, since
the tubular functions and collars vary smoothly and the estimates and
separations are strict on compact sets.

\step{The trimmed faces}
For each simplex $\sigma$ join the auxiliary metric by a segment
of metrics to one that is a product near $\sigma$, Euclidean in
its barycentric hyperplane. Extend the parametrization slightly
and use a normal tube and cutoff to obtain this metric. Choose
the preceding widths simultaneously for these finitely many paths.
The remainder of $\sigma$ after cutting its proper faces has smooth
boundary in the open simplex throughout the path. Its type is constant
by integrating a boundary velocity field, since the spatial differential
never vanishes on the moving compact boundary.

At the product metric the distance function at an active cut for
an $i$-face is
\[
 s_F=\sum_a y_a^2+\frac{(\sum_a y_a)^2}{i+1}.
\]
The perpendicular foot adds $\sum_a y_a/(i+1)$ to each remaining
coordinate and lies in $F$, so uniqueness of normal projection gives
the formula for any extension. Near the cut each $y_a$ increases
towards the barycenter and some $y_a>0$, hence this directional
derivative of $s_F$ is positive. Choose the widths small enough for
all active cuts in a rounding to retain this sign. Their smooth
minimum does too. The remainder contains the barycenter and every
radial crossing of the boundary is transverse and outward. Thus it
is a smooth disc by isotoping the radial graph to a constant.

\step{Thickenings and exterior}
Slightly extend and thicken each trimmed core to a larger ball.
At each index choose these balls disjoint of diameter $<d_0$ and
the actual tubes and roundings inside them. The new domain contains
the new skeleton in its interior. In each $i$-simplex the region
between the boundary and the trimmed disc is a topological collar.
Indeed, shrink the embedded disc in its own parametrization, then
straighten it to a small round ball by isotopy in the open simplex.
Thus $K^i\cap B_{i-1}$ retracts onto $K^{i-1}$. Adjoining the same
cores to $K^i\cap B_{i-1}$ and, up to homotopy, to $B_{i-1}$ proves
(i) by the gluing lemma. Each oriented core boundary represents the
boundary of its simplex.

Starting with $L_i=X\setminus\inter B_i$, for each $j>i$ enclose
every nonempty $L_{j-1}\cap\sigma$, $\dim\sigma=j$, compact in the
open simplex, in the relative interior of a rounded smaller simplex.
Thicken these normally to disjoint balls $Q_\sigma$ of diameter
$<d_0$. Then $L_j=L_{j-1}\setminus\bigcup_{\dim\sigma=j}\inter Q_\sigma$
misses $K^j$. Since $L_m=\varnothing$, this gives (iii).
\end{proof}

\subsection{Transport of the exterior balls}\label{subsec:transport}

\begin{lem}\label{lem:transport}
Under the hypotheses of Lemma~\ref{lem:handle}, suppose the next
handles on $W$ have disjoint enclosing balls of
diameter $<d$ and $U$ is open containing $W$ and the handles.
After sufficiently small preparation in $U$, a diffeomorphism $h$
supported in $U$ carries the next domain onto an arbitrarily thin
neighborhood of $W$ and the prepared cores as in Lemma~\ref{lem:handle},
with $\sup_x\dist(h(x),x)<3d$. Its support may be confined to any
prescribed open neighborhood $V\subset U$ of $\partial W$, the handles
and their roundings.
\end{lem}

\begin{proof}
Take disjoint open neighborhoods $O_i\Subset V$ of the handles and
roundings of diameter $<2d$. Prepare each core inside $O_i$.
Isotopy extension for neat discs in the exterior and extension across
a collar give an ambient isotopy preserving $W$ setwise, supported
in these neighborhoods \cite{Hirsch}.

Shrink the transported tubes and roundings. Two thin tubes of the
same neat core are isotopic as subsets. In tubular coordinates the
transition $F$ fixes the zero section and, for $\delta_t(x,v)=(x,tv)$,
\[
 \delta_t^{-1}F\delta_t(x,v)\longrightarrow(x,D_{\rm nor}F_x v)
 \quad(t\downarrow0)
\]
smoothly on a common small tube, with end fibers staying in $\partial W$.
Interpolate the positive quadratic forms of the resulting ellipsoids
and the corner graphs in a direction transverse to both faces. This
requires no homotopy of framings. Pass to the strongly pseudoconvex
thickening by the boundary comparison in
Section~\ref{subsec:handle-neighborhoods}. These local changes together
move points by $<2d$ since they preserve each $O_i$. Realize the final
collar and any analytic adjustment by cutoff translations of small
normal graphs in $V$, with combined displacement $<d$. Outside the
$O_i$ the boundary so far has remained on $\partial W$.
\end{proof}

Take $l=n$ in Lemma~\ref{lem:small-grid}, with $3\cdot7^l d_0$
less than a Lebesgue number of a finite coordinate cover. If necessary
shrink the vertex balls by radial isotopies supported in disjoint
slightly larger sets of diameter $<d_0$. Carry along all later
layers and exterior balls, raising the initial diameter bound to
$3d_0$. At each step transport the remaining data by $h$. Each
remaining ball $Q$ of diameter $<d$ satisfies
$\diam h(Q)\le\diam Q+2\sup_x\dist(h(x),x)<7d$.
Thus every such ball remains in some chart, with disjointness
preserved within families. By Lemma~\ref{lem:connect-balls} each
family fits in the interior of a smooth closed ball with a chart
across its boundary. If the transported $k$th layer lies in a single
chart, the total count is at most
\begin{equation}\label{eq:layer-count}
                              1+(m-k).
\end{equation}

\begin{proof}[Proof of the connected bounds in Theorem~\ref{thm:compact}]
If $TX$ is trivial as a complex bundle on one $k$-skeleton, cellular
approximation gives trivial pullback under every map from a $k$-complex.
Thus $B_k$ admits a smooth frame of $TX$. Apply
Lemmas~\ref{lem:connected-low} and~\ref{lem:transport} and take the
chart component containing the last layer, connected since $K^1$ is.
This proves \eqref{eq:layer-count}. For $k=1$ the frame
hypothesis is automatic, since a complex vector bundle over a
graph is trivial by connectedness of $\GL(n,\C)$.

For $n=2$ take $k=1$. Lemma~\ref{lem:handle} applies to arcs, and
only the arc case of Lemma~\ref{lem:targets} enters the construction
of Lemma~\ref{lem:connected-low}. Regular arcs are totally real and
relative general position gives disjoint embeddings since $2<4$.
The space of complex one-frames in $\C^2$ retracts onto $S^3$,
so $df_1$ and $B|_{TD}$ in Lemma~\ref{lem:targets} are homotopic
through nonzero tangent images relative to the end collars.
This homotopy lifts to complex frames by the bundle projection
evaluating on the tangent vector. The first layer and the three
exterior families thus give $\NC(X)\le4$.

If $c_1=0$ integrally, reduction to $\SU(n)$ gives a frame through
dimension three since its first two homotopy groups vanish. If also
$c_2=0$ and $n\ge3$, the frame extends through dimension five for
a suitable choice on the three-skeleton. Indeed
$\pi_3(\SU(n))=\Z$ and $\pi_4(\SU(n))=0$ by stability and Bott
periodicity \cite{Bott}. The degree-four obstruction is $\pm c_2$,
since $\SU(2)\to\SU(n)$ induces an isomorphism on $\pi_3$ and the
quaternionic Hopf line on $S^4$ has second Chern number $\pm1$ by
the sphere bundle sequence.
\end{proof}

\begin{shortprop}
For every complex six-sphere $X$, $N(X)=\NC(X)=\NA(X)=4$.
\end{shortprop}

\begin{proof}
Since $B_3$ has the homotopy type of a $3$-complex, $H_6(B_3)=0$.
Thus $B_3\ne X$. Take $p$ outside $B_3$ and put
$M=X\setminus\{p\}\cong\R^6$.
Use Lemmas~\ref{lem:vertices} and~\ref{lem:subcrit} through index
two with transport supported in $M$. Lemma~\ref{lem:critical} on
the tetrahedral cores puts a thin third layer in one connected chart.
Corollary~\ref{cor:overlap} and \eqref{eq:layer-count} give
$4\le N(X)\le\NC(X)\le1+(6-3)=4$. Every chart inclusion factors
through a punctured sphere.
\end{proof}

\subsection{Enclosing the low skeleton in a ball}\label{subsec:contractible}

\begin{lem}\label{lem:basis-discs}
Let $n\ge3$, $m=2n$, $1\le k\le n-1$, and $X$ be $k$-connected.
There are disjoint neat $(k+1)$-discs $E_j$ in $X\setminus\inter B_k$
such that a rounded thickening of $B_k\cup\bigcup_j E_j$ is
diffeomorphic to $D^m$.
\end{lem}

\begin{proof}
The dual handles of $B_k$ have indices at least $m-k\ge4$. Hence
$\partial B_k$ is connected and its inclusion induces an isomorphism
on $\pi_1$. The exterior is connected since each component meets
the boundary, and van Kampen identifies its fundamental group with
$\pi_1(X)=0$.

For $k=1$ represent a free basis of $\pi_1(B_1)$ by disjoint circles
on $\partial B_1$ with paths to a base point. They bound disc maps
in the exterior with prescribed product collars. Relative general
position gives disjoint embedded discs since $4<m$. Their boundaries
normally generate $\pi_1(B_1)$ and freely generate $H_1(B_1;\Z)$.

For $k\ge2$ the domain $B_k$ is $(k-1)$-connected by cellular
approximation. In integral simplicial chains, since $H_k(X)=0$,
\[
 H_k(B_k)\cong H_k(K^k)=\ker\partial_k=\operatorname{im}\partial_{k+1}.
\]
This free group is generated by the boundaries of disjoint truncated
$(k+1)$-simplices $D_i$ from Lemma~\ref{lem:small-grid}. Write a basis
as $a_j=\sum_i n_{ji}[\partial D_i]$. In disjoint product tubes
of the $D_i$ with end fibers in $\partial B_k$, take $|n_{ji}|$
parallel copies of $D_i$ with the indicated orientation. Choose
distinct normal parameters for all rows simultaneously. This avoids
intersections even at $k+1=n$, where general position alone would
allow isolated double points.

Join each row by boundary connected sums along a tree. In
$\partial B_k$ choose disjoint joining arcs avoiding the $k$-spheres
except at their ends, since $1+k<m-1$. Thicken to disjoint bands
$[0,1]\times D^k$ with prescribed oriented ends, possible since the
space of $k$-frames in $\R^{m-2}$ is connected for $k<m-2$. Push
the band interiors into an exterior collar leaving the sides on
$\partial B_k$, join to the trimmed collars of the copies, and
round, restoring product collars. Each band joins distinct balls,
giving a ball, and the change of boundary cycle bounds in
$\partial B_k$ by the band construction. Thus $[\partial E_j]=a_j$.

Let $H$ be the resulting thickening with an outward collar. Its only
possibly nonzero relative homology group $H_{k+1}(H,B_k)$ maps
isomorphically onto $H_k(B_k)$ by $[E_j]\mapsto[\partial E_j]$.
Thus $H$ is acyclic and simply connected by the choice of loops
for $k=1$ and simple connectivity of $B_k$ otherwise. It is
contractible. The dual handles have indices at least $m-k-1\ge3$,
so $\partial H$ is connected and simply connected. Remove the
interior of a small ball $D\subset\inter H$. The remainder $V$
is simply connected by van Kampen and
\[
 H_*(V,\partial D)\cong H_*(H,D)=0,\qquad
 H_*(V,\partial H)\cong H^{m-*}(V,\partial D)=0
\]
by excision and duality. Both boundary inclusions are homotopy
equivalences by Whitehead's theorem. Since $m\ge6$, the smooth
$h$-cobordism theorem \cite{Milnor} identifies $V$ with
$\partial D\times[0,1]$ relative to $\partial D$. Glue back $D$.
\end{proof}

\begin{proof}[Proof of the contractible bounds in Theorem~\ref{thm:compact}]
Work in $M=\inter H\cong\R^m$, containing $B_k$ and the auxiliary
discs. Use Lemmas~\ref{lem:vertices} and~\ref{lem:subcrit} through
index $k$ with source isotopies supported in $M$. Extend them by
the identity outside $M$ and transport both the auxiliary discs
and the exterior balls. The discs remain in $M$ throughout, while
the exterior balls need not lie in $M$. For the auxiliary discs
use Lemma~\ref{lem:subcrit} if
$k+1<n$ and Lemma~\ref{lem:critical} otherwise. Their prepared
union with the transported layer lies in a chart. As the attaching
spheres moved only by isotopy, a thin thickening there is a ball
by Lemma~\ref{lem:basis-discs}. Keep the exterior families fixed
during this last operation. They already cover the complement of
the transported $B_k$. This gives \eqref{eq:layer-count} with
smooth closed ball extensions.

For connected $X$ without higher connectivity, use the vertex
balls and the $m$ exterior families of Lemma~\ref{lem:small-grid}(iii)
at $i=0$. Lemma~\ref{lem:connect-balls} gives $m+1$ charts, also
for $n=2$.
\end{proof}

\begin{rem}\label{rem:third-layer}
On the six-sphere let $q$ count the tetrahedra and put
$b=\rank H_2(B_2;\Z)$. Since $H_2(B_3)=H_2(X)=0$,
\[
 0\longrightarrow H_3(B_3;\Z)\longrightarrow\Z^q
       \xrightarrow{\partial}\Z^b\longrightarrow0 .
\]
Since $B_3$ is simply connected and $H_2(B_3)=0$, Hurewicz
identifies $\pi_3(B_3)$ with $H_3(B_3)$. Representatives of a
basis give a homotopy equivalence $\bigvee^{q-b}S^3\to B_3$ by
Whitehead's theorem. Also $q>b$, since the
boundary of a four-simplex is a nonzero cycle in $K^3$. The
transported layer $W_3$ therefore cannot lie in a contractible
open subset of a neighborhood retracting onto it. Otherwise the
identity on $H_3(W_3)$ would factor through zero. Replacing the
tetrahedra by the $b$ auxiliary discs removes this obstruction but
leaves the original third layer to be covered.
\end{rem}

\section{Four charts with smooth ball closures}\label{sec:poles}

To avoid the obstruction in Remark~\ref{rem:third-layer}, we suspend
a thickened two-skeleton of $S^5$. One chart will join the two poles
and another will unite the remaining top-dimensional sectors at a pole.

\subsection{Angular cuts}\label{subsec:angular}
Use suspension coordinates $(t,y)\in[0,1]\times Y$, $Y=S^5\subset\C^3$,
with poles $o,s_*$ at $0,1$. We may take $z=ty$ and $(1-t)Ay$ as
holomorphic coordinates there, with $A$ real orthogonal. Indeed,
orient the parametrization and choose $\det A$ so both changes
preserve orientation. Each germ $g$ fixing zero is then isotopic
to the identity, by a path to $dg_0$ in $\GL^+(6,\R)$ followed by
$g(ux)/u$ for $0<u\le1$. Cut off the velocity fields in disjoint
pole neighborhoods.

A binary subdivision splits one region at a time by a real linear
form of norm one, signed on each child to be nonnegative there.
Use spherical distances on $Y$.

\begin{lem}\label{lem:angles}
For arbitrarily small $d>0$ there is a face-to-face binary subdivision
into convex spherical polytopes of diameter $\le d$. Each top cell
$Q$ contains a point $v_Q$ satisfying, for every cut leading to $Q$,
\begin{equation}\label{eq:binary}
                \ell(v_Q)\ge cd
\end{equation}
with $c>0$ independent of $d$.
\end{lem}
\begin{proof}
Cut by coordinate signs and order of absolute values. In the chamber
$y_1\ge\cdots\ge y_6\ge0$ cut at $y_j/y_1=k/m$, $2\le j\le6$,
$1\le k<m$, omitting cuts that do not separate interiors. Reflect
and permute this grid. It agrees on common faces since the denominator
is the largest absolute coordinate. In the section $y_1=1$ choose
the remaining coordinates at interior multiples of $1/(6m)$ in their
grid intervals, strictly decreasing within each interval. The five
available choices suffice. Every signed margin is at least $1/(6m)$
before normalizing the forms and point, which costs factors at most
$\sqrt2$ and $\sqrt6$. Radial projection has bounded derivative on
the section, so $d=C_0/m$ works for a fixed $C_0$.
\end{proof}

\subsection{Suspending the handles}
Fix $0<t_N<1/2<t_S<1$, write $B_N=\{t\le t_N\}$,
$B_S=\{t\ge t_S\}$, including the poles, and put $t_-=t_N/2$,
$T=(1+t_S)/2$. Write $Y^{(j)}$ for the $j$-skeleton.
Angular diameter is measured after projection to $Y$.

\begin{lem}\label{lem:suspend}
There are smooth compact domains $L\subset Y$, $W\subset X$ with
$Y^{(2)}\subset\inter L$ and
\begin{equation}\label{eq:caps}
               B_N\cup([t_N,t_S]\times L)\cup B_S\subset W .
\end{equation}
One obtains $W$ from the caps by attaching one $(j+1)$-handle per
$j$-face, $j=0,1,2$, up to ambient isotopy at each stage. At each
index the handles, roundings and isotopies fit in disjoint closed
six-balls in $t_-<t<T$ of angular diameter $<3d$, avoiding any
prescribed direction $y_0\notin Y^{(2)}$.
\end{lem}

\begin{proof}
Use the smooth minimum $m_\delta(a,b)=(a+b-\psi_\delta(a-b))/2$,
where $\psi_\delta$ is $|\cdot|$ convolved with an even nonnegative
smooth mollifier of mass one supported in $(-\delta,\delta)$.
The function $m_\delta$ is concave, with nonnegative partial derivatives summing to one,
and differs from $\min$ by at most $\delta/2$ downwards, only for
$|a-b|<\delta$.

\step{Angular thickening}
Starting with $L_{-1}=\varnothing$, successively thicken the vertices,
edges and two-faces to domains $L_j$ containing $Y^{(j)}$ in their
interiors. At each stage the trimmed cores $F\setminus\inter L_{j-1}$
are disjoint. Use small geodesic vertex balls and thin tubes along
great-circle edges extending slightly into these balls. On each
two-face the balls cut off corner sectors of a convex polygon.
Sufficiently narrow edge strips meet the end circles transversely,
as at width zero, and no other tubes reach the trimmed polygon.
The two defining functions restrict to independent coordinates at
these crossings, so rounding the union outwards also smooths the
remaining polygon to a disc transverse to $\partial L_1$.
Thicken these discs and put $L=L_2$.

Write $L_j=\{g_j\le0\}$ with $dg_j\ne0$ along $\partial L_j$
and $g_{-1}=1$. In a product tube of a trimmed $j$-disc, with variables
$(u,v)\in D^j\times\R^{5-j}$, take $g=g_{j-1}=1-|u|^2$ near
$|u|=1$ for $j>0$. Indeed, use transversality on the core, then
flow the boundary fibers along an extension of its collar field
with $dg$ equal to one on the field. Extend the tubular coordinates
over the disc by a metric product near the collar. For edges one
can reparametrize the longitudinal variable in the geodesic tube.
Once the product collars and the tube radius $\delta_0$ are fixed,
take the angular smoothing width $\delta$ small compared with both
the collar widths in the defining functions and $\delta_0^2$.
With $b=|v|^2-\delta_0^2$ use $g_j=m_\delta(g,b)$ at the joint
and the exposed functions elsewhere. Extend with strict signs,
keeping $g_j=g$ outside the modifications and $g_j\le g$ near
$\partial L_{j-1}$, as holds at the joints and on unchanged faces.
For each index slightly enlarged rounded tubes give disjoint
enclosing five-balls of diameter $<3d$ missing $y_0$, by compactness
and disjointness of the cores.

\step{Suspension}
For $a=(t-t_N)(t_S-t)$ take $W_0=B_N\cup B_S$ and
$W_{j+1}=\{m_\epsilon(a,g_j)\le0\}$, including the poles.
After all angular choices take a common $\epsilon>0$ sufficiently
small for the finitely many collars. Transversality gives smooth
boundaries. For nesting it suffices to consider points of $W_j$
with $a,g>0$. There $|a-g|<\epsilon$ and
$\min(a,g)\le\epsilon/2$, so $g_j\le g$ applies near the old
boundary. Monotonicity gives $m_\epsilon(a,g_j)\le0$. Clearly
$W=W_3$ satisfies \eqref{eq:caps}.

Outside $\inter W_j$ the new tube, before rounding its side,
is the transverse ball times
\[
 \{(t,u)\in[t_N,t_S]\times D^j:
                  m_\epsilon(a,1-|u|^2)\ge0\}.
\]
Indeed off the attaching collar both angular functions $g$ and
$1-|u|^2$ are bounded below by a positive constant, leaving just
$a\ge0$. The displayed body is convex by concavity, with interior
and smooth boundary by transversality, hence a $(j+1)$-disc
(an interval for $j=0$). Its entire boundary times the transverse
ball attaches to $W_j$.

\step{Rounding}
Compare the suspended domain with the rounded product attachment
$P_{j+1}$ by interpolating their local defining functions
\[
 F=m_\epsilon(a,m_\delta(g,b)),\qquad
 G=m_\delta(m_\epsilon(a,g),b),\qquad H_s=(1-s)G+sF .
\]
At vertices use $g=1$ and the same choice of $\delta$ for the
product rounding. Near the joint $a=b=0$ where $g$ is bounded
below by a positive constant, $F$ and $G$ reduce to $m_\epsilon(a,b)$
and $m_\delta(a,b)$, respectively, for sufficiently small smoothing
widths. Where $g<0$ we have $H_s\le g<0$, so the zero level misses
this region. Outside the rounding strips take the same defining
function for both domains.

Put $\mu=\min(a,g,b)$. The two successive smoothings give
\[
 \mu-\tfrac12(\epsilon+\delta)\le F,G\le\mu,\qquad
 H_s=0\ \Longrightarrow\ 0\le\mu\le\tfrac12(\epsilon+\delta).
\]
In $dm_\rho$ an entry exceeding the other by at least $\rho$
has coefficient zero. Applying this twice shows that each entry
active in $dH_s$ is within $2(\epsilon+\delta)$ of $\mu$.
Thus on $H_s=0$ each active face lies in its collar. There $da$
is nonzero in the height direction when active, while at an angular
joint $dg=-2u\cdot du$ and $db=2v\cdot dv$ are independent
since $|u|$ is near one and $|v|$ is near $\delta_0>0$.
Each active subcollection is independent, so its convex
combination $dH_s$ is nonzero.

Slightly enlarge $[t_N,t_S]$ in $(t_-,T)$ and round its products
with the enclosing five-balls. In each comparison tube consider
\[
 S=\{(s,x):0\le s\le1,\ H_s(x)=0,\ x\in\supp(F-G)\}.
\]
If either $a$ or $b$ exceeds $\mu+2(\epsilon+\delta)$, that entry
drops out of both smooth minima and $F=G$ locally. Thus on $S$ we
have $0\le a,b\le\tfrac52(\epsilon+\delta)$ and $g\ge0$.
For sufficiently small widths this confines $S$ to closed collars
of the cap boundaries and the tube wall inside the enlarged
six-ball. Choose a smooth cutoff $\chi(s,x)$ equal to one near this
compact set and supported in the interior of the six-ball where
$d_xH_s\ne0$. Extend
\[
 V_s=-\chi(s,x)(F-G)\frac{\nabla_x H_s}{|\nabla_x H_s|^2}
\]
by zero. On $H_s=0$ we have
$\partial_sH_s+d_xH_s(V_s)=(1-\chi)(F-G)=0$.
Thus the flow carries the zero levels and their inner sides to
one another. Combining the flows in the disjoint six-balls gives
$\Psi_j(P_{j+1})=W_{j+1}$ at time one.
\end{proof}

\subsection{Angular displacement}
Take $p_{\rm aux}=(1/2,y_0)$ and choose the caps by
Lemma~\ref{lem:vertices} in $M=X\setminus\{p_{\rm aux}\}$ before
fixing the mesh. Rotate the subdivision so $y_0\notin Y^{(4)}$.

\begin{lem}\label{lem:angular-move}
A diffeomorphism $h$ of $X$ supported in $V=M\cap\{t_-<t<T\}$ carries
$W$ into one holomorphic chart and satisfies off the poles
\begin{equation}\label{eq:angular}
              \dist_Y(y(h(x)),y(x))\le65d .
\end{equation}
\end{lem}
\begin{proof}
Let $\Phi$ be the transport so far, initially the identity.
With $\Phi(W_j)$ as reference, apply $\Phi\Psi_j^{-1}\Phi^{-1}$
to the next and later layers. This identifies $\Phi(W_{j+1})$
with the rounded attachment $\Phi(P_{j+1})$ to $\Phi(W_j)$,
without requiring $\Psi_j$ to fix $W_j$. Prepare its cores and
transport this attachment by $h_j$ as in Lemma~\ref{lem:transport},
using $M$ for the ambient open set and $V$ for the support.
The moving boundary and enclosures remain compact in $V$.
Update $\Phi$ to $h_j\Phi\Psi_j^{-1}$ on all remaining data.
Apply Lemma~\ref{lem:subcrit} at indices one and two and
Lemma~\ref{lem:critical} at three. The first arcs join the caps.

If $\Phi$ moves angles by at most $Dd$, each transported enclosure
has angular diameter $<(3+2D)d$. Enlarge them to disjoint open sets
relatively compact in $V$ of angular diameter $<(4+2D)d$. The
conjugated comparison and all local changes preserve each such set,
so this last bound counts only once. The final collar and analytic
adjustment together move angles by $<d$ by compactness in $V$.
Thus $D$ updates to $D+(4+2D)+1=3D+5$, giving successively
$5,20,65$. In particular, for a set of angular diameter $<4d$
and any one of its original directions $v$, every image direction
lies within $(65+4)d$ of $v$.
\end{proof}

\subsection{Charts along meridians}\label{subsec:meridians}
Use the Hermitian product linear in its first variable and put
$K(v,\eta)=\{o\}\cup\{(t,y):0<t\le T,\ \dist_Y(y,v)\le\eta\}$.

\begin{lem}\label{lem:meridian}
For some $\eta>0$, $0<t_0<T$ and $B\ge1$, every $v\in Y$ admits
a chart $G$ near $K(v,\eta)$ satisfying
\[
 \RE\langle G,v\rangle\ge t/2,\quad |G|\le2t\quad\text{on }K(v,\eta),
 \qquad |G(t,y)-ty|\le Bt^2\quad(t\le t_0,\ y\in Y).
\]
\end{lem}
\begin{proof}
On $\gamma(t)=(t,v)$ prescribe $u(\gamma(t))=tv$ and complex
isomorphisms $L_t$ taking $\dot\gamma$ to $v$ with $L_0=dz_o$,
by completing the velocity to a complex frame. The proof of
Lemma~\ref{lem:approx} applies to this free arc. Indeed extend it
slightly at both ends, straight in $z$ near zero. The longer arc
is a Stein compact. Squared normal distance to a further extension
is strictly plurisubharmonic along it by total reality. Add a small
multiple of a smooth nonnegative longitudinal function vanishing
precisely on the longer interval and take small sublevels.
Extend the jet and cut it off near the new ends by the product
rule of that lemma. Apply its supported approximation argument,
checking injectivity on the original arc.

Normalize the value and derivative at $o$ by an affine correction
close to the identity. We obtain $|(G\circ\gamma)'-v|<1/8$,
hence $|G(\gamma(t))-tv|\le t/8$. Since $G(t,y)/t$ extends at
zero with value $y$, some open $V_v\ni v$ satisfies
$|G(t,y)/t-w|<1/2$ for $y,w\in V_v$, $0<t\le T$.
Take a finite subcover and a common radius by the Lebesgue number
lemma. Taylor's theorem gives uniform $t_0,B$ for these charts.
\end{proof}

\begin{lem}\label{lem:compress}
Fix $C\ge1$, $c>0$. Let $\ell_j$ be unit real linear forms
satisfying $\ell_j(v)\ge cd$.
Suppose $o\in K\subset K(v,Cd)$ is compact and
$\ell_j(y)\ge b$ on $K$ for $0<t\le\epsilon$, where $b,\epsilon>0$.
For sufficiently small $d$, independently of $b,\epsilon$, a chart
$F$ near $K$ satisfies $F=z+O(|z|^2)$ at $o$ and
$\ell_j(F)\ge a|F|$ on $K$ for some $a>0$.
\end{lem}
\begin{proof}
Take $Cd\le\min(\eta,1/4)$, $18C^2d^2\le cd/4$, $cd\le1$.
Write $w=G(t,y)=w_1v+w'$ with $w'\perp v$. Set
\[
 F=S_\lambda(w)=\frac{w_1v}{1+\lambda w_1}
                    +\frac{w'}{(1+\lambda w_1)^2},\qquad \lambda>0 .
\]
This fixes the first jet, has inverse $S_{-\lambda}$ and has
no pole on $G(K)$. For $t>0$ put $x=\RE w_1$, $u=w/x-v$,
$s=x/(x+\lambda|w_1|^2)$ and $q=(1+\lambda\overline w_1)/(1+\lambda w_1)$.
Dividing by $X_1=\RE\langle F,v\rangle=(x+\lambda|w_1|^2)/|1+\lambda w_1|^2$
gives
\[
 F/X_1=v+\widetilde u,\qquad
 \widetilde u=s(i(\IM w_1)v+qw')/x,\qquad |\widetilde u|=s|u|.
\]
Since $|w_1|^2/x\ge x\ge t/2$, we have
$st\le2(1-s)/\lambda$ and
$|q-1|\le2\lambda|\IM w_1|/(1+\lambda x)\le2(1-s)|u|$.

Set $\tau=\min(\epsilon,t_0,Cd/(6B))$. For $0<t\le\tau$ put
$\alpha=\RE\langle y,v\rangle\ge3/4$, $u_0=y/\alpha-v$.
Then $|u_0|\le2Cd$ and
$|u-u_0|\le Bt^2(1+1/\alpha)/x\le6Bt$, so $|u|\le3Cd$ and
\[
 |\widetilde u-su_0|\le6Bst+2s(1-s)|u|^2
          \le(1-s)(12B/\lambda+18C^2d^2).
\]
Now choose $\lambda\ge\max(48B/(cd),16/(cd\tau))$. This makes
the last bound at most $(1-s)cd/2$. Comparison with
$v+su_0=(1-s)v+sy/\alpha$ gives
$\ell_j(F/X_1)\ge(1-s)cd/2+sb$. For $t\ge\tau$ use
$|u|\le |w|/x\le4$, hence $|\widetilde u|\le8/(\lambda\tau)\le cd/2$.
In both cases $|F|/X_1\le2$, so $a=\tfrac12\min(cd/2,b)$ works.
Thus $b,\epsilon$ can be specified after the mesh is fixed.
\end{proof}

\subsection{Gluing at a point}\label{subsec:cone}
Assign a unit real linear form to each branching vertex of a finite
binary tree, with opposite signs on its two children. For a leaf
$i$ and its ancestors $\nu$ write $\ell_{i\nu}$ for the signed form
and put $C_i(b)=\{z\in\C^n:\ell_{i\nu}(z)\ge b|z|\ \forall\nu\prec i\}$.
For $b>0$ these closed convex cones meet only at zero by the first
cut separating two leaves.

\begin{lem}\label{lem:cone}
Let compact sets $K_i$ in a complex $n$-fold meet pairwise just
at $o$, with coordinates $z$ centered there. Suppose holomorphic
embeddings $f_i:\Op K_i\to\C^n$ satisfy $f_i(z)=z+O(|z|^2)$ and
$f_i(K_i)\subset C_i(a)$, $0<a\le1$. Then $\bigcup_i K_i$ has
a neighborhood embedding holomorphically in $\C^n$. If the $s$-jets
at $o$ agree, $s\ge1$, one can approximate all $f_i$ through
order $s$ on $K_i$ by such embeddings preserving the common jet.
\end{lem}
\begin{proof}
Assume there is more than one leaf. Write $B_t=\{|z|<t\}$,
$\kappa=1/100$. Choose $r>0$ small enough for all $f_i$ to be
defined near $\overline B_{4r}$ with
\begin{equation}\label{eq:pole-close}
         |f_i(z)-z|\le(a/100)|z|\qquad (|z|\le4r).
\end{equation}
We impose one more smallness condition on $r$ below.

\step{Polynomial approximation}
The sets $E_i(b)=C_i(b)\cap\overline B_{3r}$ below any vertex
have polynomially convex union for $b>0$. Each leaf is convex.
At a branch with form $\ell$, the complex linear polynomial
$L(z)=\ell(z)-i\ell(iz)$ has norm one since
$|L(z)|=\max_\theta\ell(e^{i\theta}z)$. The two child unions
project into opposite sectors $\pm\RE w\ge b|w|$, $|w|\le3r$.
Their planar hulls meet just at zero with singleton joint fiber,
so Kallin's lemma \cite{Kallin,dP01} gives the induction.

For $b=a/8$ we claim there are polynomials $P_m$ with the common
jet converging through order $s$ to $f_i$ on each $E_i(b)$.
Start with Taylor polynomials on the leaves. At a branch join
polynomial approximants $P_\pm$ by
\[
 P_-+h_\epsilon(L)(P_+-P_-),\qquad
 h_\epsilon(w)=\tfrac12(1+w/\sqrt{w^2+\epsilon^2})
\]
using the principal root. This is holomorphic near the two sectors.
There $|w^2+\epsilon^2|\ge c_b(|w|^2+\epsilon^2)$ by scaling,
so $|w|^j|h_\epsilon^{(j)}|$ is uniformly bounded for $j\le s$.
Off zero $h_\epsilon$ tends locally with derivatives to the
appropriate constant $1$ or $0$. Since $|L|\ge b|z|$ on the child
sets and $P_+-P_-$ vanishes to order $s+1$, the error relative to
$P_\pm$ in order $j$ near zero is $O(|z|^{s+1-j})$, uniformly
in $\epsilon$ for the fixed child polynomials. Thus we first restrict
to a small ball about zero to control this error, then decrease
$\epsilon$ to control the error on the remaining compact sets.
The jet is unchanged. Apply Oka--Weil on a slightly larger
polynomially convex compact neighborhood, use Cauchy estimates
and subtract the Taylor error through order $s$ at zero.
Errors at the finitely many branches can thus be arbitrarily small.

\step{An auxiliary manifold}
Choose $U=\{\rho_0<0\}$ containing $\bigcup_i E_i(a/4)$,
with $\rho_0$ continuous plurisubharmonic, $\overline U\subset B_{4r}$
and
\begin{equation}\label{eq:cone-band}
 \overline U\cap\{\kappa r/2\le|z|\le3r\}
                 \subset\bigcup_i\inter C_i(a/8).
\end{equation}
Indeed separate the excluded compact set by finitely many
polynomials and take the maximum of $|p|^2-1$ and a ball constraint.
In separate copies of $\C^n$ with coordinate $u$ set
$V_i=\{\rho_i<0\}$, where $R>\max\{10r,\max_i\sup_{K_i}|f_i|\}$ and
\[
 \rho_i(u)=\max\left\{|u|^2-R^2,\
       \max_{\nu\prec i}\big((a/2)|u|-\ell_{i\nu}(u)-ar/16\big)\right\}.
\]
These convex functions give $f_i(K_i)\subset V_i$. Two strict
inclusions follow from \eqref{eq:pole-close}.
\begin{enumerate}
\item For $\kappa r/2\le |z|\le2\kappa r$ and $z\in C_i(a/8)$
we have $f_i(z)\in V_i$, since
$(a/2)|f_i(z)|-\ell_{i\nu}(f_i(z))\le(39/100)a|z|<ar/16$.
\item For $3r/4\le |z|\le2r$ and $f_i(z)\in\overline V_i$ we have
$z\in U\cap\inter C_i(a/4)$. Indeed $ar/16\le a|z|/12$, so
\[
 \ell_{i\nu}(z)\ge
 \left(\frac{99}{200}-\frac1{100}-\frac1{12}\right)a|z|
 >\frac a4|z|.
\]
\end{enumerate}
Put
\[
 \begin{aligned}
 W_0&=U\cap B_{2r}\cap
  \Big(B_{\kappa r}\cup\bigcup_i(\inter C_i(a/8)\cap f_i^{-1}(V_i))\Big),\\
 W_i&=V_i\setminus f_i(\overline B_r).
 \end{aligned}
\]
Identify $W_i\cap f_i(B_{2r}\setminus\overline B_r)$ with its
inverse image in $W_0$ by $f_i$. These images are disjoint by (ii).
The graphs are closed in $W_0\times W_i$, since the limiting radii
$r,2r$ are excluded by membership in $W_i,W_0$, respectively.
The relation is closed and the quotient map is open, giving a Hausdorff
complex manifold $W$.

A neighborhood of $K=\bigcup_iK_i$ embeds in $W$. Indeed,
$\ell_{i\nu}(z)\ge(49/50)a|z|$ on $K_i\cap B_{2r}$ by
\eqref{eq:pole-close}, so $K\cap B_{2r}\subset W_0$. Take disjoint
neighborhoods of $K_i\setminus B_r$ mapping by $f_i$ into $V_i$,
then remove $\overline B_r$ from them. They map into $W_i$ and
agree with the central chart on the overlaps. Injectivity of each
$f_i$ on its domain excludes any other identifications.

\step{Steinness}
Set $\psi_j=-\log(-\rho_j)$ where $\rho_j<0$. On $W$ use
\[
 \Psi=\begin{cases}
 \max(D,\psi_0(z)),& |z|<\kappa r,\\
 \max(D,\psi_0(z),\psi_i(f_i(z))),&\kappa r\le|z|\le r,\\
 \max(D,\psi_i(u)),&u\in W_i .
 \end{cases}
\]
The index in the middle is unique by \eqref{eq:cone-band}.
Every point of $W_0$ above radius $r$ is represented in a $W_i$.
For each $i$ the compact band in (i) maps into $V_i$ and that in
(ii) lies in $U$. Choose $D$ larger than the maxima of
$\psi_i\circ f_i$ on the former and of $\psi_0$ on the latter,
over all nonempty bands.
On both sides of $|z|=\kappa r$ the local formula then reduces to
$\max(D,\psi_0)$, and on both sides of $|z|=r$ it reduces to
$\max(D,\psi_i\circ f_i)$. Hence $\Psi$ is continuous and
plurisubharmonic across both seams.

For $M\ge D$, the sublevel $\Psi\le M$ is compact. Representatives
in $W_0$ with $|z|\le3r/2$ satisfy $\rho_0\le-e^{-M}$, also above
$r$ by (ii). Any limit of radius at least $\kappa r$ belongs to a
unique open cone by \eqref{eq:cone-band} and satisfies
$\rho_i(f_i(z))\le-e^{-M}$, even for approach from below $\kappa r$
by (i). Thus these limits stay in $W_0$. The rest is covered by
the compact sets $\{\rho_i\le-e^{-M}\}\setminus f_i(B_{3r/2})\subset W_i$.

Add to $\Psi$ a smooth nonnegative strictly plurisubharmonic
function equal to $|z|^2$ up to radius $r$, $|u|^2$ on the outer
parts and
\[
       |z|^2+\chi(|z|/r)(|f_i(z)|^2-|z|^2)
\]
on the overlaps, with a smooth cutoff from zero to one constant
near both ends. For $j\le2$ the $j$th derivatives of the difference
in parentheses are $O(r^{3-j})$ and those of the cutoff are
$O(r^{-j})$, so the correction has second derivatives $O(r)$. Choose
$r$ accordingly at the outset. This strictly plurisubharmonic
exhaustion proves Steinness by the Levi problem.

\step{Splitting and injectivity}
On $W_0$ use $P_m$ and on $W_i$ the coordinate $u$. Their differences
tend to zero on compact subsets of the overlaps by (ii). For the
ideal sheaf $\mathcal I$ of $o$, Cartan's Theorem~B gives
$H^1(W,\mathcal I^{s+1})=0$. Since the outer pieces miss $o$,
Mayer--Vietoris for $W_0$ and $\coprod_iW_i$ gives a surjection
\[
 \mathcal I^{s+1}(W_0)^n\times\prod_i\mathcal O(W_i)^n
 \longrightarrow\prod_i\mathcal O(W_0\cap W_i)^n,\qquad
 (h_j)\longmapsto(h_0-h_i)_i .
\]
The first factor is closed by continuity of Taylor coefficients.
As in Lemma~\ref{lem:approx}, the Fr\'echet open mapping theorem
gives corrections tending to zero on compact sets, after passage
to a subsequence. Subtracting them
gives holomorphic maps $F_m$ on $W$ preserving the jet. Cauchy
estimates and polynomial approximation give convergence through
order $s$ on each $K_i$ and locally near its points off $o$ by
the strict cone margin.

The limit on $K$ is injective by separation. On each $C_i(a/8)$
in a small closed ball about zero contained in $W_0$, we have
$\|dF_m-I\|<a/16$ for large $m$ by first shrinking the ball.
For points of the same $K_i$ integrate along their segment in the
convex cone. For distinct cones the separating cut gives
$|z-z'|\ge(a/8)(|z|+|z'|)$. Integration along the two radii gives
\[
 |F_m(z)-F_m(z')-(z-z')|
 \le\tfrac a{16}(|z|+|z'|)\le\tfrac12|z-z'|.
\]
Away from $o$, local $C^1$ convergence in the coordinates $f_i$
gives injectivity on fixed smaller coordinate balls for large $m$.
Any persistent collisions on $K$ would have a subsequence with
both points tending to the same point by compactness and injectivity
of the limit, contrary to the local estimates. For large $m$ the
differential is invertible on $K$, so compactness gives an embedding
near $K$.
\end{proof}

\subsection{The four domains}\label{subsec:four}

\begin{proof}[Proof of Theorem~\ref{thm:four-charts}]
Choose the caps first, fixing $T$ in Lemma~\ref{lem:meridian}.
With $C=70$ choose the mesh of Lemma~\ref{lem:angles} small
enough for Lemma~\ref{lem:compress} and $Cd<\eta$, then choose
the angular handle widths. By Lemmas~\ref{lem:suspend}
and~\ref{lem:angular-move} one chart contains
\begin{equation}\label{eq:south-chart}
            h\big(B_N\cup([t_N,t_S]\times L)\cup B_S\big).
\end{equation}
We describe the domains before applying $h$.

Take $Y^{(2)}\subset A_2\Subset\inter L$ with $A_2$ open.
For $j=3,4$ successively enclose each nonempty $F\setminus A_{j-1}$,
$\dim F=j$, in the interior of a smooth closed five-ball $D_F$
of diameter $<3d$, disjoint at each index. Indeed the remainders
are compact in the open faces. In affine sections round slightly
smaller homothetic polytopes containing these remainders in their
relative interiors and thicken normally. Set
$A_j=A_{j-1}\cup\bigcup_{\dim F=j}\inter D_F\supset Y^{(j)}$.
Thus $R_Q=Q\setminus A_4$ is compact in $\inter Q$ for each top
cell $Q$.

\step{Polar domains}
For nonempty $R_Q$ put
$K_Q=h(\{o\}\cup((0,t_S]\times R_Q))$. These sets meet only at $o$
and lie in their respective $K(v_Q,Cd)$ by \eqref{eq:angular}
and preservation of the band $t_-<t<T$. Up to height $t_-$ all
directions are unchanged. Since each nonempty $R_Q$ is compact in
$\inter Q$ and there are only finitely many cells and cuts, the
signed cuts leading to $Q$ have a common lower bound $b>0$ on the
corresponding $R_Q$. In Lemma~\ref{lem:compress} take
$\epsilon=t_-$ and this $b$. We may now choose $\lambda$
sufficiently large without changing $d$. Discarding empty leaves
and redundant cuts, apply Lemma~\ref{lem:cone} with the smallest
cone margin to obtain a chart on a neighborhood $\Omega$ of the
union of the $K_Q$. If there are no remainders, take a local
chart at $o$.

Now $h^{-1}(\Omega)$ contains a cap $t<\tau$ with $0<\tau<t_-$
and a product $(0,t_S+\sigma)\times V$ for some open
$V\supset\bigcup R_Q$, $0<\sigma<1-t_S$, by compactness above
$\tau/2$. Choose $0<2e<\tau/2$. Take smooth cutoffs $\alpha,\beta$
in $[0,1]$ supported in $V,\inter L$, respectively, and equal
to one on $\bigcup R_Q,\overline A_2$, respectively. Use the
two closed radial domains
\[
 t\le(1-\alpha(y))\tau/2+\alpha(y)(t_S+\sigma/2),\qquad
 t\ge(1-\beta(y))t_S+\beta(y)e .
\]
The first maps into $\Omega$, the second into \eqref{eq:south-chart}
since every height is available over $L$. Both are smooth balls,
as linear interpolation of either boundary function to a constant
in $(0,1)$ gives an isotopy extending ambiently away from the poles.

\step{Middle domains}
For each $j=3,4$ enclose $[2e,t_S]\times D_F$, $\dim F=j$, in
disjoint smooth closed six-balls of angular diameter $<4d$ by
slight enlargement and rounding in $(e,T)\times Y$. By
\eqref{eq:angular} each image under $h$ lies in $K(v,Cd)$ for
any direction $v$ in the original ball, since $4+65<70$ and
$h$ preserves the region $0<t<T$.
Lemma~\ref{lem:meridian} supplies a chart near each image.
Lemma~\ref{lem:connect-balls} then gives a single smooth closed
ball per index, with a chart across its boundary and all the images
in its interior. For an empty family take any small coordinate ball.

The polar interiors cover $t\le2e$ and $t>t_S$. On $[2e,t_S]$
the southern interior covers $A_2$ and the northern interior
covers all $R_Q$, since their respective radial boundaries over
these directions are $t=e$ and $t=t_S+\sigma/2$.
The remaining directions lie in the $D_F$. Thus the interiors
cover after applying $h$, with charts across all boundaries.
The equalities and intersection assertion follow from
\eqref{eq:hierarchy} and Corollary~\ref{cor:overlap}.
\end{proof}

\begin{rem}\label{rem:gluing}
Agreement on overlaps alone cannot replace the injectivity checks
in Lemmas~\ref{lem:approx} and~\ref{lem:cone}. For $0<a<\pi/2$,
$(e^{z_1},z_2,z_3)$ embeds neighborhoods of the two boxes
$|\RE z_1|,|z_2|,|z_3|\le1$ with $\IM z_1$ in $[-a,\pi+a]$
and $[\pi-a,2\pi+a]$, respectively. Yet the preimages $0$ and
$(2\pi i,0,0)$ of $(1,0,0)$ have local degree one on disjoint
small balls. Both degrees persist under small uniform perturbations.
\end{rem}

\subsection{Point blow-ups and projective three-space}\label{subsec:blowups}

\begin{thm}\label{thm:blowups}
Let $X_0$ be a complex six-sphere and $X_{j+1}=\Bl_{p_j}X_j$ for
arbitrary $p_j\in X_j$. For all $r\ge0$,
$N(X_r)=\NC(X_r)=\NA(X_r)=\NT(X_r)=4$, with smooth closed ball
extensions as in Theorem~\ref{thm:four-charts}. On the common
intersection of any ordered four-chart cover the class of
Theorem~\ref{thm:period} satisfies
\[
       \int_Z\omega_{c_3}=2+2r,\qquad \int_Z\omega_{c_1^3}=-8r .
\]
\end{thm}

\begin{prop}\label{prop:blowup}
Suppose a compact connected complex $n$-fold $M$, $n\ge2$, has
a cover by $m\ge n+1$ charts with domains diffeomorphic to $\R^{2n}$.
Then so does $\Bl_p M$ for every $p\in M$, with smooth closed ball
extensions.
\end{prop}
\begin{proof}
\step{Slitting the domains}
Exhaust each domain by smooth closed balls in its real parameters.
By compactness choose balls whose interiors cover $M$, with $p$
on none of their boundaries. For each ball missing $p$, merge it with a
disjoint small coordinate ball about $p$ by
Lemma~\ref{lem:connect-balls} and exhaust again. We now have smooth
closed balls $B_0,\ldots,B_{m-1}$ with charts near them and $p$
in every interior.

Choose distinct $x_i\in\inter B_{j(i)}\setminus B_i$ for suitable
$j(i)\ne i$, possible since the interiors cover $M$ and each
$B_i$ is proper. In common holomorphic coordinates $z$ centered
at $p$, fix short straight initial segments along distinct unit
vectors $v_i$, all inside $\bigcap_i\inter B_i$. Extend each to
a smooth arc in $\inter B_{j(i)}$ ending at $x_i$. Relative
general position away from the fixed segments gives embedded arcs
disjoint off $p$ and transverse to the respective $\partial B_i$,
since $2<2n$. Stop each at its first crossing of $\partial B_i$, obtaining
$\gamma_i$. The sets $U_i=\inter B_i\setminus\gamma_i$ cover
$M\setminus\{p\}$ since $\gamma_i\setminus\{p\}\subset U_{j(i)}$.

Each $U_i$ is diffeomorphic to $\R^{2n}$. Parametrize the arc from
the boundary and shorten it by $s\mapsto\gamma_i(\tau s)$,
$0\le s\le1$, decreasing $\tau$ from one to a small positive value.
Straighten the resulting graph over the radial collar and extend
it to a radius. Isotopy extension \cite{Hirsch} thus identifies
the slit interior with $(0,1)\times(S^{2n-1}\setminus\{\mathrm{pt}\})$.

\step{Covering the exceptional divisor}
Write $\pi:\Bl_p M\to M$ and $D_r=\{|z|<r\}$. After a unitary
change of coordinates take $v_0=e_1$. The portions of the arcs
outside their initial segments stay a positive distance from $p$,
so for some $\delta>0$ we have
\[
 \overline D_\delta\subset\bigcap_i\inter B_i,\qquad
 \gamma_i\cap\overline D_\delta=\{tv_i:0\le t\le\delta\}
 \quad\text{for every }i.
\]
Take smooth closed balls $C_i\Subset U_i$ whose interiors cover
$M\setminus D_\delta$, using the preceding parametrizations.
Retain all of $\pi^{-1}(U_0)$. Over $D_\delta$ this leaves only
the lift of the positive first ray and the exceptional divisor $E$.

For $1\le i\le n$ the affine piece over $D_r$ with homogeneous
coordinate $\xi_i\ne0$ has coordinates $z_i=\lambda$,
$z_j=\lambda w_j$ for $j\ne i$. The real change of parameters
\[
  (\lambda,w)\longmapsto(\lambda\sqrt{1+|w|^2},w)
\]
identifies it with $\Delta(0,r)\times\C^{n-1}$, diffeomorphic to
$\R^{2n}$. Thus a smooth closed ball $Q_i$ in this piece can enclose
$E_i=\{[\xi]\in E:|\xi_i|=\max_j|\xi_j|\}$ and any other prescribed
compact subset of the piece in its interior.

Choose $0<2e<\delta$ with $\overline D_{2e}\cap C_1=\varnothing$.
Use $r=2e$ for $Q_1$, including the lifted segment $te_1$,
$0<t\le e$, together with its limit in $E_1$. Since $m\ge n+1\ge3$,
we may use $U_2$. The segment $[e,\delta]e_1$ lies in $U_2$ because
$\gamma_2$ follows the ray in direction $v_2\ne e_1$ in
$\overline D_\delta$. Exhausting $U_2$ by smooth closed balls in
its real Euclidean coordinates, choose $C'_2\Subset U_2$ with
\[
              C_2\cup[e,\delta]e_1\subset\inter C'_2 .
\]
Relabel $C'_2$ as $C_2$. Only now choose the radii for $Q_i$,
$2\le i\le n$, so small that $\overline D_{r_i}\cap C_i=\varnothing$,
which is possible since each $C_i$ is compact and misses $p$.

Merge $\pi^{-1}(C_i)$ with $Q_i$ for $1\le i\le n$ by
Lemma~\ref{lem:connect-balls}. Each pair is disjoint and each member
has a chart near it. Together with $\pi^{-1}(U_0)$ and
$\pi^{-1}(\inter C_i)$ for $n<i<m$, these give $m$ charts of the
required type since the $E_i$ cover $E$. Exhaust once more to
obtain smooth closed ball extensions.
\end{proof}

\begin{proof}[Proof of Theorem~\ref{thm:blowups}]
Iterate Proposition~\ref{prop:blowup} starting with
Theorem~\ref{thm:four-charts}. Replacing a point by $\CP^2$ adds
two to the Euler characteristic, so $\int_{X_r}c_3(TX_r)=2+2r$.
Corollary~\ref{cor:multiplicity} and \eqref{eq:hierarchy} give all
four equalities. For a single blow-up $\pi:\widetilde M\to M$ of a threefold
put $u=[E]$. The canonical
bundle formula gives $c_1(T\widetilde M)=\pi^*c_1(TM)-2u$. Since the normal bundle is $\mathcal O_{\PP^2}(-1)$,
$u|_E$ is minus the hyperplane class and $\int_{\widetilde M}u^3=1$.
Positive-degree pullbacks restrict trivially to $E$, so the mixed
terms vanish and the first Chern cube decreases by eight. It starts
at zero since $H^2(X_0;\Z)=0$. Using the same partition of unity
and regular value for the two polynomials in Theorem~\ref{thm:period}
gives both periods on the same class.
\end{proof}

\begin{shortrem}
Let $Y$ be obtained from standard $\CP^n$, $n\ge2$, by any
sequence of $r\ge0$ point blow-ups. Then
\[
          N(Y)=\NC(Y)=\NA(Y)=\NT(Y)=n+1 .
\]
The $n+1$ standard affine charts have domains diffeomorphic to
$\R^{2n}$, so repeated application of Proposition~\ref{prop:blowup}
gives the upper bound. Each blow-up replaces a point by $\CP^{n-1}$,
whence
\[
    \int_Y c_n(TY)=\chi_{\rm top}(Y)=n+1+r(n-1)>0 .
\]
Corollary~\ref{cor:multiplicity} gives the lower bound.
\end{shortrem}

\begin{cor}\label{cor:family}
Every one-point blow-up of a complex six-sphere is diffeomorphic
to $\CP^3$ and non-K\"ahler. For a suitable six-sphere there is a
proper holomorphic submersion over a disc whose fibers are pairwise
non-biholomorphic blow-ups of this kind, each with $N=\NC=\NA=\NT=4$.
\end{cor}
\begin{proof}
The smooth blow-up $Y_p=\Bl_p X$ is $S^6\#\overline{\CP^3}$,
diffeomorphic to $\CP^3$ by conjugation. Its second cohomology is
generated by $u=[E_p]$. A K\"ahler class $au$ would satisfy
$a^3>0$ by volume and $-a>0$ on a line in $E_p$.

As in \cite[Introduction]{HKP00}, $Y_p\cong Y_q$ biholomorphically
exactly when $p,q$ lie in one $\Aut(X)$-orbit. Indeed the image of
$E_p$ has class $[E_q]$ by the cube computation. If distinct from
$E_q$, it would have intersection number $-1$ with a line in $E_q$
not contained in it, impossible for an effective divisor.
The map and its inverse therefore descend continuously by the
quotient property and holomorphically by Hartogs' theorem.
Conversely an automorphism taking $p$ to $q$ lifts.

Take Engel's fibration $f:X\to\PP^1$ with the hexagon model,
$|12\psi(a_0+a_1)|=1$ and $0<|u|\ll1$ in his notation
\cite[Propositions~2.6 and~2.8, Corollary~3.9 and Theorem~4.1]{En26}.
It has smooth complex two-tori away from $0,1,\infty$, fibers of
multiplicities three and four at $0,1$, and a reduced singular fiber
at $\infty$. For $g\in\Aut(X)$ and a regular fiber $F$, the form
$(f\circ g)^*\omega_{\rm FS}|_F$ is semipositive and exact since
$H^2(X;\R)=0$. Wedging with a K\"ahler form on $F$ gives a
nonnegative density of integral zero, so the original form vanishes.
Thus $f\circ g$ is constant on each regular fiber. By properness
the image of $(f,f\circ g)$ is an irreducible analytic set. Over
the regular values, local holomorphic sections of $f$ show that it
is a graph. Hence it is a curve whose normalization projects with
degree one to the first factor, giving $f\circ g=\varphi_g\circ f$. Applying this to
$g^{-1}$ shows that $\varphi_g$ is an automorphism. The three
distinct fiber types force it to fix $0,1,\infty$, hence to be
the identity.

A local holomorphic section $s:D\to X$ over regular values now
meets distinct orbits. Blowing up its graph in $X\times D$ gives
a proper holomorphic submersion to $D$ with fibers $Y_{s(t)}$.
Indeed, near the graph the change $(z,t)\mapsto(z-z(s(t)),t)$
makes the blow-up a product locally over $D$. Apply
Theorem~\ref{thm:blowups}.
\end{proof}

\section{Covers by biholomorphic balls}\label{sec:ball}

In the local assertion of Theorem~\ref{thm:ball}, a \emph{coordinate
domain} is a connected open set admitting a holomorphic chart.
For a possibly disconnected open subset of $\C^n$ the conclusion
about $2n$ families in Proposition~\ref{prop:localballs} still holds.

A polydisc cannot be exhausted by ball domains for $n>1$. Indeed, if
$r\Delta^n\subset V\subset\Delta^n$ and $A$ is the derivative at zero of
a biholomorphism $\mathbb B^n\to V$ fixing zero, Schwarz's lemma on
lines gives $\|Av\|_\infty\le |v|$ and $r|A^{-1}w|\le\|w\|_\infty$.
Since $\|A(A^{-1}e_j)\|_\infty=1$, averaging over signs gives
\[
 n\le\sum_j|A^{-1}e_j|^2
 =2^{-n}\sum_{\sigma\in\{-1,1\}^n}|A^{-1}\sigma|^2\le r^{-2}.
\]

\subsection{Planar configurations}\label{subsec:chain}
For $K_r=\overline{\mathbb B}^{\,n}\cup[0,4]e_1
\cup(4e_1+r\overline{\mathbb B}^{\,n})$, Forn{\ae}ss and Stout
\cite[p.~24]{FS82} enclosed $K_{1/16}$ in a ball domain in any
neighborhood of $K_2$ and asked for a basis of ball neighborhoods of $K_1$.

\begin{proof}[Proof of Theorem~\ref{thm:chains}]
If $P$ is a point, concentric balls suffice. Otherwise the
complement of $P$ in the sphere is connected by hypothesis
and simply connected since $P$ is connected. Map $\Delta$
conformally onto this complement, taking $0$ to infinity.
The complements of the images of concentric closed subdiscs of
radii increasing to one are bounded simply connected neighborhoods
of $P$. They form a basis, since the inverse image of the complement
of any prescribed neighborhood is compact in $\Delta$. This proves
the theorem for $n=1$.

Write $D_j=\overline\Delta(c_j,r_j)$. We need only use discs of
positive radius in the construction below, since a ball of radius
zero already lies in $P\times\{0\}$. Extend the constants
$\tfrac12\log r_j$ on $D_j$ to a continuous real function $\lambda$
on $P$ by the Tietze extension theorem, taking $\lambda=0$ if
there are no such discs. The arcs have area zero,
so $\inter P=\bigcup_j\inter D_j$ and $\lambda$ is holomorphic there.
By Mergelyan's theorem \cite{FFW20} choose a polynomial $p_\epsilon$
with $\|p_\epsilon-\lambda\|_P<\epsilon$. Put
$b_\epsilon=\exp(p_\epsilon+2\epsilon)$, so $|b_\epsilon|^2>r_j$
on $D_j$. Choose a neighborhood $G_\epsilon$ as above so small that
each $z\in G_\epsilon$ admits $z'\in P$ with
$|z-z'|+|p_\epsilon(z)-p_\epsilon(z')|<\epsilon$.

For a Riemann map $g:\Delta\to G_\epsilon$ and $f=g^{-1}$,
the weighted Roper--Suffridge map \cite{RS95}
\[
 (\zeta,\eta)\longmapsto
 \big(g(\zeta), b_\epsilon(g(\zeta))\sqrt{g'(\zeta)}\,\eta\big)
\]
maps $\mathbb B^n$ biholomorphically onto the domain over $G_\epsilon$
given by $|w|^2<|b_\epsilon(z)|^2R_\epsilon(z)$, where
$R_\epsilon=(1-|f|^2)/|f'|$. The square root exists since $g'\ne0$.
On $\inter D_j$, Schwarz--Pick applied to $f(c_j+r_j\zeta)$ gives
$R_\epsilon(z)\ge(r_j^2-|z-c_j|^2)/r_j$. Thus the domain contains
all the prescribed closed balls and $P\times\{0\}$.

For points $(z_\epsilon,w_\epsilon)$ in these domains as
$\epsilon\downarrow0$, normalize Riemann maps
$h_\epsilon:\Delta\to G_\epsilon$ by $h_\epsilon(0)=z_\epsilon$.
Then $R_\epsilon(z_\epsilon)=|h_\epsilon'(0)|$. Since $G_\epsilon$
lies in the $\epsilon$-neighborhood of $P$, Montel's theorem gives
a subsequence converging locally uniformly to $h:\Delta\to P$.
Thus $h_\epsilon'(0)\to h'(0)$, and comparison with the points
$z'\in P$ chosen above gives
$|b_\epsilon(z_\epsilon)|\to e^{\lambda(h(0))}$. Consequently
$w_\epsilon$ is bounded and has a limit point $w$ with
$|w|^2\le e^{2\lambda(h(0))}|h'(0)|$. Either $h$ is constant and
$w=0$, or $h(\Delta)\subset\inter D_j$ for some $j$ by openness,
and Schwarz--Pick gives $|w|^2\le r_j^2-|h(0)-c_j|^2$.
In either case the limit is in the prescribed compact set, proving
eventual containment in every neighborhood.
\end{proof}

\begin{rem}
For unit radii take $b_\epsilon=1$, since Schwarz--Pick is strict
on each open disc. This includes $K_1$.

More generally, the conclusion of Theorem~\ref{thm:chains} holds
for any nonempty compact connected set $P\subset\C$ with connected
complement such that
\[
             \inter P=\bigcup_{j=1}^m\Delta(c_j,r_j),
\]
where the discs have pairwise disjoint closures and $m=0$ is allowed.
Use these centers and radii in the compact set of the theorem.
Indeed, the only use of the area-zero property of the arcs was to
identify $\inter P$. The Tietze extension of the constants
$\tfrac12\log r_j$ on the closed discs is holomorphic on $\inter P$,
so Mergelyan's theorem still applies. Take $\lambda=0$ if $m=0$.
In the limit argument, a nonconstant $h$ has connected open image
in $P$, hence takes values in a single disc. If $m=0$, only the
constant case can occur.
\end{rem}

A \emph{closed coordinate ball} is the image of
$\overline{\mathbb B}^{\,n}$ under a holomorphic embedding of a
neighborhood of it.

\begin{lem}\label{lem:ball-join}
In a connected complex $n$-fold, $n\ge2$, any finite family of disjoint
closed coordinate balls lies in the interior of a single such ball.
\end{lem}
\begin{proof}
Work in a common connected chart $V\subset\C^n$ by
Lemma~\ref{lem:connect-balls}. Enlarge the balls slightly in their
parametrizations to disjoint balls $g_j(\overline{\mathbb B}^{\,n})$
in $V$. On the unit balls centered at $4je_1$ prescribe
$z\mapsto g_j(z-4je_1)$. Map the intervening segments to disjoint
smooth embedded arcs in the exterior, matching the prescribed maps
on end collars. This is possible by connectedness of the exterior
and relative general position in real dimension at least four.
Extend the end derivatives along each gap to smooth complex
isomorphisms taking $e_1$ to the velocity, using connectedness of
the stabilizer of $e_1$.

The model chain is a Stein compact by Theorem~\ref{thm:chains}.
Lemma~\ref{lem:approx} gives a holomorphic embedding into $V$ near
the chain approximating these data. Take the uniform error smaller
than the distance from each original closed ball to the boundary of
its enlargement. On each model sphere the straight-line homotopy
then avoids the corresponding original ball, so the degree about
each of its points remains one. Thus the image of the open model
ball contains that closed ball. Apply Theorem~\ref{thm:chains} in
the embedding neighborhood and take the image of a sufficiently
large concentric closed subball in the resulting ball coordinates.
\end{proof}

\subsection{A tube and its transverse lattice}\label{subsec:lattice}
Write $z=x+iy$, $w\in\C^{n-1}$ and set $a=3/4$. The cross section
$D=\{(y,w): |y|<\pi/3,\ |w|^2<\cos(2ay)\}$ is convex by concavity
of cosine on $[-\pi/2,\pi/2]$. The map
\[
 \Phi(z,w)=\big(\tanh(az),w/\cosh(az)\big),\qquad
 1-|\Phi(z,w)|^2=\frac{\cos(2ay)-|w|^2}{|\cosh(az)|^2}
\]
takes $\R\times D$ biholomorphically to $\mathbb B^n$, since its
first component maps the strip bijectively to $\Delta$. For $L>0$,
the closed coordinate ball
$K_L=\Phi^{-1}(\tanh(aL)\overline{\mathbb B}^{\,n})$
lies in $[-L,L]\times D$ by $|\tanh(az)|\ge|\tanh(ax)|$.
For every compact $C\subset D$ there is $M>0$ with
\begin{equation}\label{eq:tube}
 [-L+M,L-M]\times C\subset\inter K_L\qquad(L>M).
\end{equation}
Indeed, for $|x|\le L-M$ we have
$|\cosh(az)|/\cosh(aL)\le 2e^{-aM}$, which we take smaller than
the minimum of $\sqrt{\cos(2ay)-|w|^2}$ on $C$.

\begin{lem}\label{lem:lattice}
Let $k=2n\in\{4,6\}$ and let $P$ project orthogonally onto
$H=\{u\in\R^k:\sum u_i=0\}$. Identify $H$ isometrically with the
transverse space, taking the $y$-axis along
$(1,\ldots,1,-1,\ldots,-1)/\sqrt k$ with equal blocks.
Color $\sqrt2 Pm\in\Lambda=\sqrt2 P\Z^k$ by $\sum m_i\bmod k$.
The closed Voronoi cell $C$ at zero lies in $D$, and translates of
$D$ by distinct centers of the same color are disjoint.
\end{lem}
\begin{proof}
For $u\in C$, comparison with $\sqrt2 P{\bf1}_I$, $|I|=j$, gives
$\sum_{i\in I}u_i\le\sqrt2\,j(k-j)/(2k)$. These are the partial
sums of $b=\frac{\sqrt2}{2k}(k-1,k-3,\ldots,1-k)$.
For the decreasing rearrangement $u^*$, summation by parts gives
\[
 \langle u^*,b\rangle-|u|^2
 =\sum_{j=1}^{k-1}(u_j^*-u_{j+1}^*)\sum_{i=1}^j(b_i-u_i^*)\ge0,
\]
since both totals vanish. Hence
$|u|^2\le|b|^2=(k^2-1)/(6k)\le35/36$. For $t=y^2\le1$ the
alternating Taylor bounds give
\[
 1-\tfrac98t+\tfrac3{16}t^2
 \le\cos(3y/2)\le1-\tfrac98t+\tfrac{27}{128}t^2,
\]
where $\frac{27}{128}-\frac{729}{46080}>\frac3{16}$.
For $u=(y,w)\in C$ we have $|y|<1<\pi/3$ and $|w|^2\le35/36-t$.
The lower bound exceeds $35/36-t$ by
$\tfrac3{16}(t-\tfrac13)^2+\tfrac1{144}$, so $C\subset D$.

The kernel of $P$ on $\Z^k$ consists of integral constant vectors,
so the color is well defined. Subtracting the integral mean from a
same-color difference of indices, we obtain a half-difference of
centers $v=(y,w)=m/\sqrt2$ with $0\ne m\in H\cap\Z^k$. Then $|v|^2\ge1$
and $t=2(m_1+\cdots+m_n)^2/k$ is either at least $4/3>(\pi/3)^2$
or at most $1/2$. In the latter case the upper bound gives
\[
 \cos(3y/2)-(1-t)\le t(27t-16)/128\le0,
 \qquad 1-t\le |w|^2 .
\]
Thus $v\notin D$, even in the equality case $t=0$. An intersection
of the two translates would put $v$ in $(D-D)/2=D$ by central
symmetry and convexity.
\end{proof}

\subsection{The local bound}\label{subsec:localballs}
\begin{prop}\label{prop:localballs}
For $n=2,3$, every compact set $A$ in an open set $V\subset\C^n$ is
covered by the interiors of finitely many closed coordinate balls
in $V$ in $2n$ families, disjoint within each family.
If $V$ is connected, $2n$ ball domains suffice and the bound is sharp.
\end{prop}
\begin{proof}
Use $\Lambda,C$ from Lemma~\ref{lem:lattice} and $M$ from
\eqref{eq:tube}. Choose $\delta>0$ with the closed
$2\delta$-neighborhood of $A$ in $V$, and $h>0$ with
$h\diam D<\delta$ and $\delta/(2h)>M$.
For $q\in h\Lambda$ let $E_q$ be the axial projection of
$A\cap(\R\times(q+hC))$. Only finitely many $E_q$ are nonempty.
The open $\delta$-neighborhood of each $E_q$ in $\R$ is bounded,
so it has finitely many components, each of length at least $2\delta$. For each component
$(x_0-l,x_0+l)$ take the ball
\begin{equation}\label{eq:trim}
 (x_0,q)+hK_L,\qquad L=(l-\delta/2)/h ,
\end{equation}
and give it the color of $q/h\in\Lambda$.
It lies over the interval trimmed by $\delta/2$ at each end and
projects transversely into $q+hD$. Each point of the ball is within
$\delta$ axially of some $x'\in E_q$ and within $\delta$ transversely
of a corresponding point of $A$. Hence the ball lies in $V$.
For a fixed center the trimmed intervals are disjoint. For distinct
centers of one color even the transverse projections are disjoint
by Lemma~\ref{lem:lattice}.

For $(x,u)\in A$ and \emph{any} $q$ with $u\in q+hC$, the component
containing $x$ satisfies $|x-x_0|\le l-\delta<h(L-M)$.
Since $(u-q)/h\in C$, \eqref{eq:tube} gives interior coverage
by the ball for this $q$. In particular this holds for every
incident cell when $u$ lies on a cell boundary.

In connected $V$ apply Lemma~\ref{lem:ball-join} to each color.
For sharpness take $A=\T^{2n-1}$ smoothly embedded in $\R^{2n}$
and $V$ a tubular neighborhood, where $\T^j=\R^j/\Z^j$.
Start with $S^1\subset\R^2$. The oriented hypersurface
$\T^j\subset\R^{j+1}$ has trivial normal line bundle, hence trivial
normal two-plane bundle in $\R^{j+2}$. A small normal circle bundle
gives the next embedding of $\T^{j+1}$.
Given a cover of $A$ by ball domains in $V$, restrict a contraction
of each domain to its intersection with $A$ and compose with the
retraction $V\to A$. This yields a categorical cover of $A$.
The nonzero product of the $2n-1$ degree-one generators requires
at least $2n$ sets.
\end{proof}

\subsection{Reusing the local families}\label{subsec:reuse}
\begin{proof}[Proof of Theorem~\ref{thm:ball}]
Proposition~\ref{prop:localballs} gives the local assertion. Every
nonempty intersection in a ball cover is Stein, being a closed
diagonal complex submanifold of a product of balls. By Cartan's
Theorem~B and Leray's theorem the cover computes
$H^n(X,K_X)\cong H^0(X,\mathcal O_X)^*\ne0$ by Serre duality.
Hence at least $n+1$ members are necessary.

For the upper bound cover $X$ by finitely many compact sets in
charts and treat them successively. Maintain $2k$ families of
closed coordinate balls, $k=2n$, disjoint within each family,
with all boundary intersections transverse. Start with empty
families. In the current chart $U$ remove all previous ball
interiors from the current compact set to obtain a compact remainder
$A$. Skip the step if $A$ is empty. At every point of $A$ at most
$k$ old balls meet, by transversality in real dimension $k$.

\step{Assigning families}
For $1\le b\le 2k$ let $B_b$ be the union of family $b$ and
$d_b=\min(1,\dist(\,\cdot\,,B_b))$ in a fixed metric, with
$d_b=1$ if $B_b=\varnothing$. The $k$th largest distance is
continuous and positive on $A$. Choose $0<t_1<\cdots<t_k$ below
its minimum. For $1\le i\le k$ define $F_{i,b}$ by the conditions
\begin{equation}\label{eq:reuse}
 x\in A,\quad d_b(x)\ge t_i,\quad
 \#\{c<b:d_c(x)>t_i\}\le i-1\le\#\{c<b:d_c(x)\ge t_i\}.
\end{equation}
They avoid $B_b$ and are closed, since a violation of either
counting inequality persists locally. For each $i$ they cover
$A$ as $b$ varies, by taking the $i$th index with $d_b(x)\ge t_i$
in increasing index order. For fixed $b$ they are disjoint, since
membership for both $i<j$ would give
$j-1\le\#\{c<b:d_c(x)\ge t_j\}\le\#\{c<b:d_c(x)>t_i\}\le i-1$.

\step{One lattice per chart}
For each $b$ choose disjoint open neighborhoods
$V_{i,b}\subset U\setminus B_b$ of the nonempty $F_{i,b}$.
In chart coordinates use the same lattice, origin and coloring for
all pairs $(i,b)$. By compactness and finiteness choose one
$\delta>0$ so that the closed $2\delta$-neighborhood of each
$F_{i,b}$ lies in $V_{i,b}$, then one $h$ as in
Proposition~\ref{prop:localballs}. Form the intervals in
\eqref{eq:trim} separately for each pair and put only balls of
color $i$ into family $b$, numbering colors from $1$ to $k$.
Disjointness follows from the neighborhoods and the proposition.
To check coverage of $(x,u)\in A$, take $q$ with
$u\in q+hC$, let $i$ be its color, and choose $b$ with
$(x,u)\in F_{i,b}$. The construction for this pair covers the
point by the interior of a ball for $q$.

By compactness the new balls still cover $A$ by interiors after a
small common decrease of their parameter radii to $r_*<1$.
Choose the actual radii successively in $(r_*,1)$. For each
parametrization $g$, restrict $|g^{-1}|^2$ in its domain to all
intersections of previously fixed boundaries, including the old
ones. These intersections are smooth by induction. By Sard's
theorem the finitely many restrictions have a common regular
value in $(r_*^2,1)$. Taking its square root as radius ensures
transversality, including avoidance of zero-dimensional intersections.
Shrinking preserves disjointness. After the last step,
Lemma~\ref{lem:ball-join} gives at most $2k=4n$ ball domains,
with charts extending across their closures.
\end{proof}

On $\CP^n$ the balls of radius $R>\sqrt n$ in the standard affine
charts attain the lower bound, by choosing a denominator of maximal
modulus. Whether four ball domains suffice on a complex six-sphere
remains open. The local sharpness example requires containment in $V$.

\section{Torus families over punctured curves}\label{sec:torus}

\subsection{Periods and cuts}\label{subsec:torus-proof}
For $f:Y\to B$ as in Theorem~\ref{thm:torus}, Grauert's base
change theorem \cite{Grauert} gives a rank-$d$ bundle $E=f_*T_{Y/B}$
with $f^*E\simeq T_{Y/B}$ by evaluation, since all holomorphic
vector fields on a complex torus are translation invariant.
These fields commute and are complete on each compact fiber.
Holomorphic dependence of their flows gives a fiberwise transitive
holomorphic action of $E$ with period lattices $\Lambda_t$ of rank $2d$.

For a local holomorphic section $s$ the orbit map
$v\mapsto v\cdot s(t)$, $v\in E_t$, is locally biholomorphic on the
total space. Hence each period continues uniquely as a local
holomorphic section. A continued basis still generates the lattice
nearby. Otherwise take extra periods over points tending to the
central parameter and reduce them modulo the continued basis to
nonzero vectors with coefficients in $[-1/2,1/2]$. A subsequence
converges to a period of the central fiber. Its coefficients are
integral, hence zero. This contradicts local injectivity of the
orbit map near the zero vector, since each reduced period and
the zero vector over the same point have the same image.
Thus $\Lambda$ is a local system and $Y$ a torsor under $J=E/\Lambda$.
The exact sequence of sheaves of sections
\[
 0\longrightarrow\Lambda\longrightarrow\mathcal O(E)
 \longrightarrow\mathcal O(J)\longrightarrow0
\]
gives $H^1(B,\mathcal O(J))=0$, since $H^1(B,\mathcal O(E))=0$
by Cartan's Theorem~B on the Stein curve $B$ and
$H^2(B,\Lambda)=0$ since $B$ has the homotopy type of a graph.
Thus the differences of local sections form a coboundary. After
translation the sections agree, giving a global zero section
which identifies $Y$ with $E/\Lambda$. With this common origin
changes of period coordinates are integral linear maps.

For every $s\ge1$ choose simply connected coordinate domains
$D_1,\ldots,D_s\subset B$ so each point lies in all but at most one.
Indeed, on the compactification draw a graph with the punctures
as vertices and complement an open disc. Use the usual $2g$ loops
based at one puncture cutting a genus-$g$ surface into a polygon
and join any remaining punctures by a tree meeting the boundary
at one copy of the base vertex. In genus zero just take a tree.
Make $s$ copies disjoint off the punctures using parallel arcs in
each edge strip and distinct radii to the center in each vertex
disc. Each copy is isotopic to the original relative to the vertices.
Its complement $D_l$ has a plane coordinate by uniformization.

Put $\alpha_l=e^{-l}$ and $I_l=(\alpha_l,\alpha_l+1)$ for $l\ge1$.
The following observation controls how many cuts a point can meet.
\begin{lem}\label{lem:cuts}
For fixed $x\in\R^m$ and a rational row space
$V\subset\Q^{1\times m}$, at most $\dim_{\Q}V$ indices $l$ admit
$u_l\in V$ with $u_lx-\alpha_l\in\Q$.
\end{lem}
\begin{proof}
A rational dependence among these rows would contradict the
rational independence of $1,e^{-1},e^{-2},\ldots$, which follows
from the transcendence of $e$.
\end{proof}

\subsection{The chart count}
\begin{lem}\label{lem:cat-cover}
A connected covering $\widehat Y\to Y$ of manifolds satisfies
$\cat(\widehat Y)\le\cat(Y)$. For a closed connected aspherical
$m$-manifold $M$, $\cat(M)=m+1$.
\end{lem}
\begin{proof}
Lift each categorical homotopy to the full preimage starting at
the inclusion, then contract the resulting discrete fiber in
$\widehat Y$ by choosing paths to a common point.

For the second assertion \cite{CLOT}, put $\pi=\pi_1(M)$.
A categorical cover by $k$ sets gives a $\pi$-equivariant map
$\widetilde M\to L=\pi^{*k}$ to the join of $k$ copies of the
discrete group. Use local sections of the universal cover over
the sets to label lifts by elements of $\pi$, with weights from
a subordinate partition of unity. Locally only finitely many
labels occur on the supports. Since $L$ is a free $\pi$-complex
and $\widetilde M$ is contractible, equivariant cell extension gives
a map back with composite equivariantly homotopic to the identity
by the same extension on the cylinder. Thus $\mathrm{id}_M$ factors
up to homotopy through $L/\pi$ of dimension $k-1$.
Now $H_m(M;\Z/2)\ne0$ gives $k\ge m+1$, and the dimension bound
for category gives equality.
\end{proof}

\begin{proof}[Proof of Theorem~\ref{thm:torus}]
Include the zero subsystem among the choices of $\Lambda'\subset
\Lambda$ in the theorem. For $r=\rank\Lambda'$ put $q=2d-r$ and
use $s=q+2$ base domains as above. On each $D_l$ mark the lattice
by a basis whose last $r$ vectors span $\Lambda'$, using primitivity.
Make these vectors the last $r$ members of a holomorphic frame of $E$.
Indeed the quotient by their complex span is trivial by Oka--Grauert
on the contractible Stein curve \cite{Forstneric}, and a frame lifts
by Cartan's Theorem~B.

In this frame let $\Pi_l(t):\R^{2d}\to\C^d$ be the real isomorphism
with the periods as columns. In the holomorphic coordinates
$(t,\zeta)$ of $E$ take the open set
\begin{equation}\label{eq:torusbox}
 t\in D_l,\qquad x=\Pi_l(t)^{-1}_{\R}\zeta,\qquad
 (x_1,\ldots,x_q)\in I_l^q .
\end{equation}
The real inverse only specifies the domain. For two lifts of the
same point of $Y$ in \eqref{eq:torusbox}, the difference $x-x'$
lies in $\Z^{2d}$ and its first $q$ entries belong to $(-1,1)$,
so they vanish. In the chosen frame the remaining periods act by
integral translations in the last $r$ complex coordinates.
These translations preserve \eqref{eq:torusbox} and are precisely
the identifications made by the map
\[
 (t,\zeta)\longmapsto
 \big(t,\zeta_1,\ldots,\zeta_{d-r},
       e^{2\pi i\zeta_{d-r+1}},\ldots,e^{2\pi i\zeta_d}\big),
\]
with the exponential terms omitted for $r=0$. Its differential is
invertible, so it descends to an injective local biholomorphism
on the image in $Y$. In real period coordinates the chart domain
is diffeomorphic to $D_l\times I_l^q\times\T^r$.

Fix a point in $Y_t$ with class $[x]\in\T^{2d}$ in a reference
marking. In each available marking it has class $[A_lx]$ for
$A_l\in\GL(2d,\Z)$. Missing the chart requires a row $u_l$ among
the first $q$ rows with $u_lx-\alpha_l\in\Z$, since $I_l$ misses
just the class of $\alpha_l$ modulo $\Z$. These rows annihilate
$\Lambda'_t$ in the reference marking, so they lie in a rational
space of dimension $2d-r=q$. By Lemma~\ref{lem:cuts} at most $q$
of the at least $q+1$ available indices can fail.
This proves the connected bound and, taking $r=0$, the contractible
bound.

For the reverse inequality pull back to the connected cover of
$B$ associated with an infinite cyclic subgroup of its nontrivial
free fundamental group. The pulled-back bundle $\widehat Y$ is a
connected cover of $Y$ since the fibers are connected. The new
base has the homotopy type of a graph, so a loop representing a
generator is a homotopy equivalence from the circle. Pullback
along this loop induces a homotopy equivalence on total spaces
by the homotopy exact sequences of the bundles and Whitehead's
theorem. In real period coordinates the bundle over the circle is
the mapping torus $M_A$ of the period monodromy $A\in\GL(2d,\Z)$.
It is a closed $(2d+1)$-manifold with universal cover
$\R^{2d}\times\R$. Thus Lemma~\ref{lem:cat-cover} gives
\[
 2d+2=\cat(M_A)=\cat(\widehat Y)\le\cat(Y)\le\NA(Y)\le\NT(Y)\le2d+2.
\]

On a small disc $D$ choose $d$ members of a lattice basis
complex-linearly independent at its center, shrinking $D$ to
preserve independence. Taking all $D_l=D$ requires only $q+1$
indices. Thus $r=d$ gives $\NC(Y_D)\le d+1$ and $r=0$ gives
$\NT(Y_D)\le2d+1$. The nonzero product of the $2d$ degree-one
generators on $Y_D\simeq\T^{2d}$ gives $\cat(Y_D)\ge2d+1$,
so $\cat(Y_D)=\NA(Y_D)=\NT(Y_D)=2d+1$.
\end{proof}

\begin{cor}\label{cor:regular}
For the fibration $f:X\to\PP^1$ of Corollary~\ref{cor:family}, let
$X^\circ=f^{-1}(\PP^1\setminus\{0,1,\infty\})$. Then
\[
  2\le N(X^\circ)\le\NC(X^\circ)\le4
  <6=\cat(X^\circ)=\NA(X^\circ)=\NT(X^\circ).
\]
\end{cor}
\begin{proof}
The restriction of $f$ over the thrice-punctured sphere is a
holomorphic submersion with complex two-tori as fibers. It is proper
since the preimage of any compact subset of the base is closed in
the compact manifold $X$ and lies in $X^\circ$. The base has free
fundamental group of rank two. Theorem~\ref{thm:torus} with $d=2$
therefore gives the three equalities.

Put $Z=f^{-1}(\{0,1,\infty\})$. This is a proper closed analytic
subset of the connected manifold $X$, so it has empty interior.
Let $U$ be any of the four connected chart domains given by
Theorem~\ref{thm:four-charts}. We show that $U\setminus Z$ is path
connected. Given two points of $U\setminus Z$, join them in $U$
by a finite chain of coordinate balls, possible since $U$ is
connected. Choose a point outside $Z$ in each consecutive overlap.
It suffices to join the resulting pairs of points within the
respective balls while avoiding $Z$.

In ball coordinates, the complex affine line through two distinct
such points cuts the ball in a disc. Its intersection with $Z$ is
a proper closed analytic subset of the disc, hence discrete.
The compact segment between the points therefore meets $Z$ only
finitely often. Detouring around these intersections in small
pairwise disjoint subdiscs gives the required path. Thus the four
charts restrict to connected charts covering $X^\circ$, and
$\NC(X^\circ)\le4$.

Finally, each coordinate function of a global chart on $X^\circ$
would be constant on any fiber by the maximum modulus principle,
since the fiber is compact and connected. This contradicts
injectivity on a positive-dimensional fiber. Hence $N(X^\circ)\ge2$,
and $N(X^\circ)\le\NC(X^\circ)$ by definition.
\end{proof}

\section*{AI Assistance Disclosure}

The authors used ChatGPT (OpenAI) in the preparation of this
manuscript to explore mathematical ideas, develop and refine
proof strategies, examine arguments for potential gaps, and
improve the organization and exposition of the paper.
The authors have independently verified all AI-assisted
mathematical arguments and take full responsibility for the
content of the manuscript.

\end{document}